\documentclass[a4paper,11pt,leqno]{amsart}

\usepackage{amsmath,amssymb,amsthm,mathtools}
\usepackage{geometry,microtype,enumitem}
\usepackage[hidelinks]{hyperref}
\usepackage{cleveref}

\allowdisplaybreaks[1]
\AtBeginDocument{%
 \setlength{\abovedisplayskip}{8pt plus 2pt minus 2pt}%
 \setlength{\belowdisplayskip}{8pt plus 2pt minus 2pt}%
 \setlength{\abovedisplayshortskip}{4pt plus 2pt}%
 \setlength{\belowdisplayshortskip}{6pt plus 2pt minus 2pt}%
}
\hypersetup{
  bookmarksdepth=2,
  pdfauthor={Fagui Li, Tong Liu, Wenjiao Yan},
  pdftitle={Rigidity of Closed Hypersurfaces in S4 with Two Constant Curvature Functions}
}

\makeatletter
\def\@textbottom{\vskip 0pt plus 36pt\relax}
\renewcommand{\section}{\@startsection{section}{1}%
  \z@{.9\linespacing\@plus.5\linespacing}{.55\linespacing}%
  {\normalfont\large\scshape\centering}}
\makeatother

\numberwithin{equation}{section}

\newtheorem{theorem}{Theorem}[section]
\newtheorem{proposition}[theorem]{Proposition}
\newtheorem{lemma}[theorem]{Lemma}

\theoremstyle{remark}

\newcommand{\R}{\mathbb R}
\newcommand{\Sph}{\mathbb S}

\newcommand{\rank}{\operatorname{rank}}

\title[Two constant curvature functions in \(\Sph^4\)]%
  {Rigidity of closed hypersurfaces in \(\Sph^4\)\\
   with two constant curvature functions}

\author[F.\,G. Li]{Fagui Li}
\address{Frontier Interdisciplinary Domain, \newline\hspace*{\parindent}%
Beijing Institute of Technology, Zhuhai, Guangdong 519088, P. R. China.}
\email[Fagui Li]{lifagui@bitzh.edu.cn}

\author[T. Liu]{Tong Liu}
\address{School of Mathematical Sciences, Laboratory of Mathematics and Complex Systems,\newline\hspace*{\parindent}%
Beijing Normal University, Beijing 100875, P. R. China.}
\email[Tong Liu]{tt@mail.bnu.edu.cn}

\author[W.\,J. Yan]{Wenjiao Yan}
\address{School of Mathematical Sciences, Laboratory of Mathematics and Complex Systems,\newline\hspace*{\parindent}%
Beijing Normal University, Beijing 100875, P. R. China.}
\email[Wenjiao Yan]{wjyan@bnu.edu.cn}

\thanks{F. G. Li is partially supported by NSFC (No.~12501061),
the Guangdong Provincial Association for Science and Technology
Youth Talent Support Program (No.~SKXRC2026424), and the Research
Start-up Funding of Beijing Institute of Technology (No.~5640011253301).}
\thanks{W. J. Yan is partially supported by NSFC (Nos.~12271038 and~12526205).}
\subjclass[2020]{Primary 53C42; Secondary 53C20, 53C24}
\keywords{Hypersurface in a sphere, mean curvature, Gauss--Kronecker curvature, scalar curvature, isoparametric hypersurface, Chern conjecture}

\begin{document}

\begin{abstract}
We classify closed immersed hypersurfaces of \(\mathbb S^4\)
with any two of the mean, scalar and Gauss--Kronecker curvatures
constant. Each connected component is isoparametric, unless it
is minimal with vanishing Gauss--Kronecker curvature and
non-constant scalar curvature. This exception cannot occur for
embedded hypersurfaces.
\end{abstract}

\maketitle
\vspace{-0.6\baselineskip}

\section{Introduction}

Let \(x:M^3\to\mathbb S^4\)
be an immersed hypersurface, with shape operator \(A\), second
fundamental form \(h\) and principal curvatures
\(\lambda_1,\lambda_2,\lambda_3\). Write
\[
 H=\operatorname{tr}A,\qquad S=|h|^2,\qquad K=\det A.
\]
Here \(H\) is the unnormalized mean curvature and \(K\) the
Gauss--Kronecker curvature. The scalar curvature satisfies
\begin{equation}\label{eq:R-HS}
 R=6+H^2-S.
\end{equation}
Thus \(H\), \((R-6)/2\) and \(K\) are the elementary symmetric
functions of the principal curvatures. If all three are constant,
the hypersurface is isoparametric, that is, its principal curvatures
are constant. We ask when two of them suffice. We pass to the unit-normal
cover when necessary.

The pair \(H,R\) is already understood. De Almeida and
Brito~\cite{AlmeidaBrito1990} proved isoparametricity under the
assumption \(R\ge0\). Chang~\cite{Chang1993} and Cheng and
Wan~\cite{ChengWan1993} independently removed this assumption.
For minimal hypersurfaces, this is the three-dimensional case of
the strong Chern conjecture~\cite{ChangJDG1993}. See also
\cite{GeTang2012,ScherfnerWeissYau2012}. More recently, Qian and
Tao~\cite[Corollary~1.3]{QianTao2026} showed that the same conclusion
holds locally.

De Almeida and Brito~\cite[Problem~1]{AlmeidaBrito1997}
asked for the corresponding classification for the pairs \(H,K\)
and \(R,K\). They proved isoparametricity for constant \(R,K\)
when \(R\ge0\), and for constant \(H,K\) when \(K\ne0\) and
\(H/K\ge-3\)~\cite[Theorems~1.3 and~1.4]{AlmeidaBrito1997}.
In 2007, de Almeida, Brito and de Sousa~\cite{AlmeidaBritoSousa2007}
claimed a classification covering the remaining cases. A gap in their
cutoff argument was pointed out by Scherfner and
Weiss~\cite[pp.~6, 8]{ScherfnerWeiss2008} and later discussed by
Scherfner, Weiss and Yau~\cite[Section~4]{ScherfnerWeissYau2012}.
The following theorem completes the classification.\enlargethispage{2\baselineskip}

\begin{theorem}\label{thm:classification}
Let \(x:M^3\to\mathbb S^4\) be a closed immersed hypersurface.
If any two of \(H,K,R\) are constant, then each connected component
satisfies exactly one of the following:
\begin{enumerate}[label=\textup{(\roman*)}]
\item The hypersurface is isoparametric.
\item \(H=K=0\), and \(R\) is non-constant.
\end{enumerate}
\end{theorem}

In case \textup{(i)}, \(x\) restricts on each component to a finite
covering of a geodesic sphere, a standard product of a circle and
a two-sphere, or a Cartan isoparametric hypersurface, up to ambient
isometry~\cite{Chang1993}. The last family consists of
regular tubes around the Veronese surface~\cite{Cartan1939}.
Ramanathan's theorem~\cite[Theorem~2.5]{Ramanathan1990} describes
case \textup{(ii)} by polar maps of compact branched minimal
surfaces. We recall this description after the proof of
Theorem~\ref{thm:classification}.

Embeddedness excludes the second alternative.

\begin{theorem}\label{thm:embedded}
Let \(M^3\subset\mathbb S^4\) be a closed embedded hypersurface.
If any two of \(H,K,R\) are constant, then each connected component
of \(M\) is isoparametric.
\end{theorem}

In particular, a connected closed embedded minimal hypersurface
with constant Gauss--Kronecker curvature is congruent to an
equator, the minimal Clifford hypersurface or the minimal Cartan
hypersurface.

The main analytic step is a sharp lower bound for \(H/K\).

\begin{theorem}\label{thm:B}
Let \(x:M^3\to\mathbb S^4\) be a closed immersed hypersurface
with constant \(H,K\) and \(K\ne0\). Then
\[
                         \frac{H}{K}\ge-3.
\]
Equality holds if and only if, on each connected component,
\(x\) is a finite covering of a non-minimal Cartan isoparametric
hypersurface.
\end{theorem}

Cartan's family satisfies \(H+3K=0\)
\cite[\textup{(5.4)}]{AlmeidaBrito1997}, so its non-minimal
members attain equality. Theorem~\ref{thm:B}, together with
the result of de Almeida and Brito, settles the pair \(H,K\)
when \(K\ne0\). It also excludes constant \(R<0,K\ne0\):
the polar immersion has constant \(H^*,K^*\), with
\[
 K^*=\frac1K,\qquad \frac{H^*}{K^*}=\frac{R-6}{2}<-3.
\]
For \(K=0\), we prove locally that constant \(H\) implies \(H=0\).
The case of constant \(R<0\) and \(K=0\) is ruled out by the
classification of complete rank-two hypersurfaces due to
Bryant, Florit and Ziller~\cite[Theorem~1]{BFZ2025}.

We indicate the proof of Theorem~\ref{thm:B}.
Suppose that \(H/K<-3\). We first exclude repeated principal
curvatures in Section~\ref{sec:principal-curvatures-and-bound}.
At a critical point of \(S\), the constancy of \(H,K\) then gives
\(d\lambda_i=0\). In Section~\ref{sec:critical-data} we derive
compatibility equations for the second covariant derivatives of
\(h\). At a minimum of \(S\), these equations reduce to two
polynomial equations of degree at most two if \(\nabla h\ne0\).
The condition \(\nabla^2S\ge0\) excludes their common roots in
the admissible range. If \(\nabla h=0\), a matrix identity and
a trace condition give the contradiction. These arguments are
given in Section~\ref{sec:minimum-proof}, where we complete the
proof of Theorem~\ref{thm:B}. We then prove
Theorem~\ref{thm:classification} in Section~\ref{sec:immersed}.

For Theorem~\ref{thm:embedded}, the remaining case is \(H=K=0\).
Unless the hypersurface is totally geodesic, the great circles
of relative nullity form a circle bundle over a closed surface.
The antipodal map interchanges the two sides of the hypersurface.
Its action restricts the base to a sphere or a real projective
plane. Restrictions on
three-manifolds embedded in \(\mathbb S^4\)~\cite{CH,Hillman},
together with the holomorphic curve associated to the nullity
circles, then force the Cartan model. The proof is given in
Section~\ref{sec:embedded}.

\section{Preliminaries}\label{sec:preliminaries}

\subsection{Curvature identities}

Let \(x:M^3\to\mathbb S^4\) be an immersed hypersurface with induced
metric \(g\) and local unit normal \(\nu\).
In an orthonormal frame, our conventions are
\[
 d\nu=-dx\circ A,\qquad h_{ij}=g(Ae_i,e_j).
\]
Let \(I\) denote the identity on \(TM\). We use \(g\) to regard
the Hessian \(\nabla^2 S\) as a self-adjoint endomorphism.
To choose a global normal, we pass to a component of the
unit-normal cover. Reversing the normal by \(\nu\mapsto-\nu\) gives
\[
 (H,K,R)\mapsto(-H,-K,R).
\]
Both \(H/K\), when defined, and the condition \(H=K=0\) are
therefore independent of this choice. Hence the two alternatives
in Theorem~\ref{thm:classification} descend to the original immersion.

We take \(\Delta=\operatorname{tr}_g\nabla^2\), so the Laplacian is
nonpositive at a maximum. We write the covariant derivatives as
\[
 h_{ijk}=(\nabla_kh)_{ij},\qquad
 h_{ijkl}=(\nabla_l\nabla h)_{ijk},\qquad
 h_{ijklm}=(\nabla_m\nabla^2h)_{ijkl}.
\]
For the function \(S\), our notation is
\[
 S_i=(\nabla S)_i,\qquad S_{ij}=(\nabla^2S)_{ij},\qquad
 \Delta S=\sum_i S_{ii}.
\]
The Gauss, Codazzi and Ricci equations take the form
\begin{equation}\label{eq:full-Gauss}
 R_{ijkl}=\delta_{ik}\delta_{jl}-\delta_{il}\delta_{jk}
          +h_{ik}h_{jl}-h_{il}h_{jk},
\end{equation}
\begin{equation}\label{eq:full-Codazzi}
 h_{ijk}=h_{ikj},
\end{equation}
\begin{equation}\label{eq:full-Ricci}
 h_{ijkl}-h_{ijlk}
 =\sum_r\bigl(h_{ir}R_{rjkl}+h_{jr}R_{rikl}\bigr).
\end{equation}
Unless otherwise stated, we choose a local orthonormal frame
\(\{e_1,e_2,e_3\}\) such that the second fundamental form is
diagonal at \(p\), i.e.,
\[
 h_{ij}(p)=\lambda_i\delta_{ij}.
\]
It follows from \eqref{eq:full-Gauss}--\eqref{eq:full-Ricci} that
\begin{equation}\label{eq:B-Ricci-U}
 h_{iikk}-h_{kkii}
 =(\lambda_i-\lambda_k)(1+\lambda_i\lambda_k).
\end{equation}
For the higher derivatives, we follow the conventions
of~\cite[Section~1]{Chang1993}. The identities we need are
\begin{equation}\label{eq:double-differentiated-Ricci}
 h_{ijklm}-h_{ijlkm}
 =\sum_r\bigl(h_{irm}R_{rjkl}+h_{jrm}R_{rikl}
             +h_{ir}R_{rjkl;m}+h_{jr}R_{rikl;m}\bigr),
\end{equation}
\begin{equation}\label{eq:double-third-Ricci}
 h_{ijklm}-h_{ijkml}
 =\sum_r\bigl(h_{rjk}R_{rilm}+h_{irk}R_{rjlm}
                            +h_{ijr}R_{rklm}\bigr).
\end{equation}
\begin{equation}\label{eq:double-Gauss-derivative}
 R_{ijkl;m}
 =h_{ikm}h_{jl}+h_{ik}h_{jlm}
              -h_{ilm}h_{jk}-h_{il}h_{jkm}.
\end{equation}
The contraction of \eqref{eq:full-Gauss} recovers \eqref{eq:R-HS}.

Two covariant derivatives of \(S=|h|^2\), evaluated at \(p\), give
\begin{equation}\label{eq:double-S-Hessian}
 S_{ij}
 =2\sum_{r,s}\bigl(h_{rsi}h_{rsj}+h_{rs}h_{rsij}\bigr) =2\sum_{r,s}h_{rsi}h_{rsj}
   +2\sum_r\lambda_rh_{rrij}.
\end{equation}
When \(H\) is constant, Simons' identity and its contraction read
\begin{align}
 (\Delta h)_{ij}&=(3-S)h_{ij}+H(A^2)_{ij}-H\delta_{ij},
 \label{eq:B-Simons-tensor}\\
 \frac12\Delta S
 &=|\nabla h|^2+\sum_{i,j}h_{ij}(\Delta h)_{ij}
 =|\nabla h|^2+(3-S)S+H\operatorname{tr}(A^3)-H^2.
 \label{eq:contracted-Simons}
\end{align}
Indeed, \eqref{eq:B-Simons-tensor} follows by contracting
\eqref{eq:full-Ricci} and applying \eqref{eq:full-Gauss}.
If \(H\) is constant, we also have
\begin{equation}\label{eq:CMC-Peng-Terng}
 \frac12\Delta|\nabla h|^2
 =|\nabla^2h|^2+(9-S)|\nabla h|^2-\frac32|\nabla S|^2
 +3\sum_{i,j,k}\lambda_i(H-\lambda_i+2\lambda_j)h_{ijk}^2.
\end{equation}
In~\cite[Section~2]{XuXu1012}, this identity is written with mean
curvature \(H/3\). With our convention \(H=\operatorname{tr}A\),
it becomes \eqref{eq:CMC-Peng-Terng}. It requires only that \(H\)
be constant.

\subsection{Constant mean and Gauss--Kronecker curvatures}

For the remainder of this section, assume that \(H\) and \(K\)
are constant. Newton's identity then reads
\begin{equation}\label{eq:intro-f3}
 \operatorname{tr}(A^3)=\frac32HS-\frac12H^3+3K.
\end{equation}
Taking two covariant derivatives of \eqref{eq:intro-f3} and
evaluating at \(p\) gives
\begin{equation}\label{eq:second-newton-expansion}
 \sum_r(\lambda_r^2-H\lambda_r)h_{rrij}
 =\sum_{r,s}(H-\lambda_r-\lambda_s)h_{rsi}h_{rsj}.
\end{equation}
For distinct \(r,s,t\), we have
\(\lambda_r^2-H\lambda_r=\lambda_s\lambda_t-(H^2-S)/2\).
Together with \(\Delta H=0\), \eqref{eq:B-Simons-tensor} yields
\[
 \sum_r(\lambda_r^2-H\lambda_r)(\Delta h)_{rr}
 =3K(3-S)+KH^2-\frac H2(H^2-S).
\]
The trace of \eqref{eq:second-newton-expansion} in \(i,j\) therefore becomes
\begin{equation}\label{eq:double-smooth-identity}
 0=\Delta K=\left(\frac H2-3K\right)S+9K+KH^2-\frac{H^3}{2}
   -H|\nabla h|^2+2\sum_{i,j,r,s}h_{ij}h_{irs}h_{jrs}.
\end{equation}
Three covariant derivatives of \eqref{eq:intro-f3} give the next
identity at \(p\). We have used the symmetry in \(r,s\) to combine
the terms:
\begin{equation}\label{eq:double-third-newton-expansion}
\begin{aligned}
 &\sum_r\lambda_r(\lambda_r-H)h_{rrijk}
   +2\sum_{r,s,t}h_{rsi}h_{stj}h_{trk}\\
 &\qquad=\sum_{r,s}(H-2\lambda_r)
       (h_{rsik}h_{rsj}+h_{rsi}h_{rsjk}+h_{rsk}h_{rsij}).
\end{aligned}
\end{equation}
No distinctness assumption is needed in
\eqref{eq:second-newton-expansion}--\eqref{eq:double-third-newton-expansion}.

Suppose now that the principal curvatures at \(p\) are distinct. Set
\[
 F(t)=t^3-Ht^2+\frac{H^2-S}{2}t-K.
\]
The characteristic equation and its derivative give
\begin{equation}\label{eq:B-characteristic-poly}
 F(\lambda_i)=\lambda_i^3-H\lambda_i^2
       +\frac{H^2-S}{2}\lambda_i-K=0,
 \qquad F'(\lambda_i)=\prod_{j\ne i}(\lambda_i-\lambda_j).
\end{equation}

The Cayley--Hamilton identity is
\begin{equation}\label{eq:B-characteristic-tensor}
 A^3-HA^2+\frac{H^2-S}{2}A-KI=0.
\end{equation}
Differentiate \eqref{eq:B-characteristic-tensor} once and take
the \((i,i)\)-component at \(p\). We obtain
\begin{equation}\label{eq:B-dlambda}
 h_{iik}=\frac{\lambda_i}{2F'(\lambda_i)}S_k.
\end{equation}

At a critical point of \(S\), \eqref{eq:B-dlambda} allows at most
one independent component of \(\nabla h\).

\begin{lemma}\label{lem:B-first-order}
Assume that \(H\) and \(K\) are constant. If \(p\) is a critical
point of \(S\) with distinct principal curvatures, then at \(p\) we have
\begin{align}
 h_{11k}=h_{22k}=h_{33k}&=0\qquad(k=1,2,3),
 \label{eq:B-diagonal-first-vanish}\\
 |\nabla h|^2&=6h_{123}^2.
 \label{eq:B-gradA-t}
\end{align}
Only the six permutations of \(h_{123}\) can be nonzero among
the components of \(\nabla h\).
\end{lemma}

\begin{proof}
At the critical point, \(S_k=0\), so \eqref{eq:B-dlambda}
gives \(h_{iik}=0\). The symmetry supplied by
\eqref{eq:full-Codazzi} proves the remaining assertions.
\end{proof}

Taking two covariant derivatives of \eqref{eq:B-characteristic-tensor}
and using \eqref{eq:B-diagonal-first-vanish} at the critical point
\(p\), we obtain from the \((i,i)\)-component
\[
 0=F'(\lambda_i)h_{iikl}-\frac{\lambda_i}{2}S_{kl}
   +2\sum_{j\ne i}(2\lambda_i+\lambda_j-H)h_{ijk}h_{ijl}.
\]
Using \(2\lambda_i+\lambda_j-H=F'(\lambda_i)/(\lambda_i-\lambda_j)\),
we can write this as
\begin{equation}\label{eq:B-mixed-eigenvalue-Hessian}
 \frac{\lambda_i}{2F'(\lambda_i)}S_{kl}
 =h_{iikl}
   +2\sum_{j\ne i}\frac{h_{ijk}h_{ijl}}{\lambda_i-\lambda_j}.
\end{equation}

Finally, Lagrange interpolation of the constant, linear and
quadratic polynomials at the roots in
\eqref{eq:B-characteristic-poly} gives
\begin{equation}\label{eq:B-reconstruction-Lagrange}
 \sum_i\frac1{F'(\lambda_i)}=0,\qquad
 \sum_i\frac{\lambda_i}{F'(\lambda_i)}=0,\qquad
 \sum_i\frac{\lambda_i^2}{F'(\lambda_i)}=1.
\end{equation}

\section{Exclusion of repeated principal curvatures}
\label{sec:principal-curvatures-and-bound}
\label{sec:double-calculation}

The identities \eqref{eq:B-dlambda} and
\eqref{eq:B-mixed-eigenvalue-Hessian} require distinct principal
curvatures. Before applying them at a minimum of \(S\), we prove
the following pointwise result.

\begin{proposition}\label{prop:double-root-exclusion}
Suppose that a hypersurface of \(\mathbb S^4\) has constant
\(H,K\), with \(K\ne0\) and \(H/K<-3\). Then its principal
curvatures are distinct everywhere.
\end{proposition}

\begin{proof}
Choose the unit normal so that \(H<0<K\). Suppose that two
principal curvatures coincide at a point \(p\). After relabeling,
we have \(\lambda_1=\lambda_2<0<\lambda_3\) at \(p\), and hence
\[
 H=2\lambda_1+\lambda_3,\qquad K=\lambda_1^2\lambda_3,\qquad 0<-\frac{\lambda_3}{\lambda_1}<2,\qquad
 0<-\lambda_1\lambda_3<\frac{2+\lambda_3/\lambda_1}{3}<\frac23.
\]

\smallskip\noindent\emph{The first derivatives.}
Differentiating \(H\) and \(K\) and evaluating at \(p\), we obtain
\begin{equation}\label{eq:double-first-constraints}
 h_{33k}=h_{11k}+h_{22k}=0,\qquad \nabla S=0.
\end{equation}
With \(\lambda_1=\lambda_2\) and
\eqref{eq:double-first-constraints}, the identity
\eqref{eq:double-smooth-identity} becomes
\begin{equation}\label{eq:double-first-derivative-size}
\begin{aligned}
2\lambda_3(h_{111}^2+h_{112}^2)
 &=-\lambda_1(\lambda_1-\lambda_3)^2(1+\lambda_1\lambda_3)
   -H(h_{113}^2+h_{123}^2)\\
 &\ge-\lambda_1(\lambda_1-\lambda_3)^2
       (1+\lambda_1\lambda_3)>0.
\end{aligned}
\end{equation}
On the unit circle in the principal plane for \(\lambda_1\),
choose \(e_1\) at a maximum of
\(h_{111}=(\nabla h)(e_1,e_1,e_1)\).
By \eqref{eq:double-first-derivative-size}, this odd cubic is not
identically zero. Its maximum is therefore positive, so
\(h_{111}>0\). Differentiation in the \(e_2\)-direction at the
maximum gives \(3h_{112}=0\). Equations~\eqref{eq:full-Codazzi}
and \eqref{eq:double-first-constraints} now imply
\begin{equation}\label{eq:double-first-components}
 h_{122}=-h_{111},\qquad h_{223}=-h_{113},\qquad
 h_{112}=h_{222}=h_{33k}=0.
\end{equation}

\begin{samepage}
\smallskip\noindent\emph{The second derivatives.}
The identities \(\sum_r h_{rrij}=0\) and \(\lambda_1=\lambda_2\) give
\[
 \sum_r(\lambda_r^2-H\lambda_r)h_{rrij}
 =(\lambda_3-\lambda_1)(\lambda_3+\lambda_1-H)h_{33ij}
 =\lambda_1(\lambda_1-\lambda_3)h_{33ij}.
\]
Using the symmetry in \(r,s\), we can therefore write
\eqref{eq:second-newton-expansion} as
\begin{equation}\label{eq:double-second-determinant}
\sum_r h_{rrij}=0,\qquad
 \lambda_1(\lambda_1-\lambda_3)h_{33ij}
   =\sum_{r,s}(H-2\lambda_r)h_{rsi}h_{rsj}.
\end{equation}
\end{samepage}%
Next differentiate \eqref{eq:double-smooth-identity} in direction \(l\).
At \(p\), we have \(S_l=0\) by \eqref{eq:double-first-constraints}.
After division by \(2\), the result is
\begin{equation}\label{eq:double-directional-linear-system}
 \sum_{i,j,k}(2\lambda_i-H)h_{ijk}h_{ijkl}
 +\sum_{i,j,r,s}h_{ijl}h_{irs}h_{jrs}=0,
 \qquad l=1,2,3.
\end{equation}
The Codazzi equation makes \(h_{ijkl}\) symmetric in its first
three indices. At this point, the Ricci identity
\eqref{eq:full-Ricci} and Simons' identity
\eqref{eq:B-Simons-tensor} read
\[
\begin{aligned}
h_{ijkl}-h_{ijlk}
&=(\lambda_i-\lambda_j)(1+\lambda_i\lambda_j)
  (\delta_{ik}\delta_{jl}-\delta_{il}\delta_{jk}),\\
\sum_k h_{ijkk}
&=\bigl((3-S)\lambda_i+H\lambda_i^2-H\bigr)
  \delta_{ij}.
\end{aligned}
\]
We claim that \(h_{2223}\) determines all second covariant
derivatives of \(h\). Fix the principal curvatures and the first
derivatives of \(h\). Consider the homogeneous system associated
with \eqref{eq:double-second-determinant},
\eqref{eq:double-directional-linear-system} and the two identities
above. In this system, the Codazzi and Ricci identities impose
symmetry in all four indices, and
\eqref{eq:double-second-determinant} reduces to
\[
 \sum_i h_{iijk}=0,\qquad h_{33jk}=0.
\]
With \eqref{eq:double-first-components}, the homogeneous form of
\eqref{eq:double-directional-linear-system} becomes
\[
  4\lambda_3h_{111}h_{111l}
  +2H(h_{113}h_{113l}+h_{123}h_{123l})=0
  \qquad(l=1,2,3).
\]
Set \(l=3,1,2\), in this order. Since
\(h_{1123}=-h_{2223}\) and \(h_{1223}=-h_{1113}\), we obtain
\[
 h_{1113}=0,\qquad
 2\lambda_3h_{111}h_{1111}=Hh_{123}h_{2223},\qquad
 2\lambda_3h_{111}h_{1112}=Hh_{113}h_{2223}.
\]
Because \(\lambda_3h_{111}\ne0\), setting \(h_{2223}=0\) forces
the homogeneous solution to vanish. This proves uniqueness.
For the original system, direct substitution verifies the
following solution for each prescribed \(h_{2223}\).

\begingroup
\medmuskip=3mu \thickmuskip=4mu
\begin{align}
 h_{1111}={}&h_{2222}\notag\\
 ={}&\tfrac34(\lambda_1-\lambda_3)(1+\lambda_1\lambda_3)
 +\frac{(4\lambda_1^2-2\lambda_1\lambda_3+4\lambda_3^2)h_{113}^2
       -H^2h_{123}^2}{4\lambda_1\lambda_3(\lambda_1-\lambda_3)}
 +\frac{Hh_{123}h_{2223}}{2\lambda_3h_{111}},\label{eq:double-table-first}\\[3pt]
 h_{1112}={}&h_{1121}=\frac{(8\lambda_1^2-10\lambda_1\lambda_3-\lambda_3^2)
          h_{113}h_{123}}{4\lambda_1\lambda_3(\lambda_1-\lambda_3)}
 +\frac{Hh_{113}h_{2223}}{2\lambda_3h_{111}},\label{eq:double-table-second}\\[3pt]
 h_{1122}={}&h_{1221}=(\lambda_1-\lambda_3)(1+\lambda_1\lambda_3)-h_{1111}
 +\frac{\lambda_3(h_{113}^2+h_{123}^2)}
              {\lambda_1(\lambda_1-\lambda_3)}.\label{eq:double-table-third}
\end{align}
\endgroup
Here \eqref{eq:double-table-third} is obtained from
\eqref{eq:double-second-determinant} and \eqref{eq:full-Ricci}.

Up to the symmetries in \eqref{eq:full-Codazzi}, the other entries are
\begin{equation}\label{eq:double-second-components}
\begin{aligned}
 h_{1113}=h_{1131}
 &=-\frac{3\lambda_3h_{111}h_{113}}
                 {2\lambda_1(\lambda_1-\lambda_3)},\\
 h_{1123}=h_{1132}=h_{1231}
 &=\frac{2\lambda_3h_{111}h_{123}}
                 {\lambda_1(\lambda_1-\lambda_3)}-h_{2223},\\
 h_{1133}=h_{2233}
 &=-\frac{\lambda_3(h_{113}^2+h_{123}^2)}
                 {\lambda_1(\lambda_1-\lambda_3)},\\
 h_{1222}=h_{2221}&=-h_{1112},\\
 h_{1223}=h_{1232}=h_{2231}
 &=-\frac{\lambda_3h_{111}h_{113}}
                 {2\lambda_1(\lambda_1-\lambda_3)},\\
 h_{1233}=h_{1332}=h_{2331}&=0,\\
 h_{1331}=h_{2332}
 &=h_{1133}-(\lambda_1-\lambda_3)(1+\lambda_1\lambda_3),\\
 h_{1333}=h_{3331}&=-4h_{1223},\qquad h_{2232}=h_{2223},\\
 h_{2333}=h_{3332}&=-h_{1123}-h_{2223},\qquad h_{3333}=-2h_{1133}.
\end{aligned}
\end{equation}
We next compute the Hessian. Using \(\lambda_1=\lambda_2\),
substitute \eqref{eq:double-second-determinant} into
\eqref{eq:double-S-Hessian} and symmetrize in \(r,s\). This gives
\[
\begin{aligned}
 S_{ij}
 &=2\sum_{r,s}h_{rsi}h_{rsj}+2(\lambda_3-\lambda_1)h_{33ij}\\
 &=2\sum_{r,s}\left(1-\frac{H-\lambda_r-\lambda_s}{\lambda_1}\right)
     h_{rsi}h_{rsj}
 =2\left(1-\frac{\lambda_3}{\lambda_1}\right)
     \sum_{r,s=1}^{2}h_{rsi}h_{rsj},
\end{aligned}
\]
where we used \(h_{33i}=0\), as given by
\eqref{eq:double-first-constraints}.
Applying \eqref{eq:double-first-components}, we obtain
\[
 S_{11}=S_{22}=4\left(1-\frac{\lambda_3}{\lambda_1}\right)h_{111}^2,
 \qquad
 S_{33}=4\left(1-\frac{\lambda_3}{\lambda_1}\right)
             (h_{113}^2+h_{123}^2).
\]
Combining these equalities gives the weighted Hessian identity
\begin{equation}\label{eq:double-weighted-hessian}
 \lambda_3^2(S_{11}+S_{22})+4\lambda_1^2S_{33}
 =8\left(1-\frac{\lambda_3}{\lambda_1}\right)
  \bigl[\lambda_3^2h_{111}^2
       +2\lambda_1^2(h_{113}^2+h_{123}^2)\bigr].
\end{equation}

\smallskip\noindent\emph{Elimination of the third derivatives.}
We seek a quadratic equation for \(h_{2223}\). Taking two derivatives
of \eqref{eq:double-smooth-identity} and dividing by \(-2\) gives
\begin{equation}\label{eq:double-hessian-contraction}
\begin{aligned}
0={}&\sum_{i,j,k}(H-2\lambda_i)
       \bigl(h_{ijk}h_{ijklm}+h_{ijkl}h_{ijkm}\bigr)-\sum_{i,j,r,s}h_{ijlm}h_{irs}h_{jrs}\\
&-2\sum_{i,j,r,s}
       \bigl(h_{ijl}h_{irsm}+h_{ijm}h_{irsl}\bigr)h_{jrs}+\frac14(6K-H)S_{lm}.
\end{aligned}
\end{equation}

We will eliminate the third derivatives from this equation.
Take \(l=m=1,2,3\) in \eqref{eq:double-hessian-contraction},
with respective weights \(\lambda_3^2,\lambda_3^2,4\lambda_1^2\),
and divide the sum by \(4\lambda_1^5\).
These weights also allow us to eliminate the Hessian terms \(S_{ll}\) by
\eqref{eq:double-weighted-hessian}. For the third derivatives, write
\[
 \lambda_3^2(h_{ijk11}+h_{ijk22})+4\lambda_1^2h_{ijk33}
 =\lambda_3^2\sum_l h_{ijkll}+(4\lambda_1^2-\lambda_3^2)h_{ijk33}.
\]
Commuting the derivative indices twice, we obtain
\[
 \sum_l h_{ijkll}=\sum_l h_{ijllk}
   +\sum_l(h_{ijkll}-h_{ijlkl})+\sum_l(h_{ijlkl}-h_{ijllk}).
\]
The derivative of \eqref{eq:B-Simons-tensor}, with \(S_k=0\),
gives the first identity below.
Equations~\eqref{eq:double-differentiated-Ricci} and
\eqref{eq:double-third-Ricci} give the other two.
\begin{equation}\label{eq:double-laplacian-first-derivative}
\begin{aligned}
 \sum_l h_{ijllk}
   &=[3-S+H(\lambda_i+\lambda_j)]h_{ijk},\\
 \sum_l(h_{ijkll}-h_{ijlkl})
   &=\sum_{r,l}(h_{irl}R_{rjkl}+h_{jrl}R_{rikl}
               +h_{ir}R_{rjkl;l}+h_{jr}R_{rikl;l}),\\
 \sum_l(h_{ijlkl}-h_{ijllk})
   &=\sum_{r,l}(h_{irl}R_{rjkl}+h_{jrl}R_{rikl}+h_{ijr}R_{rlkl}).
\end{aligned}
\end{equation}

Next compare \(h_{ijk33}\) with \(h_{33ijk}\).
The symmetry of the first three indices gives
\[
\begin{aligned}
h_{ijk33}-h_{33ijk}
={}&(h_{ijk33}-h_{ij3k3})+(h_{3ijk3}-h_{3ij3k})+(h_{i3j3k}-h_{i33jk}).
\end{aligned}
\]
We evaluate the first and third differences by
\eqref{eq:double-differentiated-Ricci}, and the second by
\eqref{eq:double-third-Ricci}.
Equations~\eqref{eq:full-Gauss} and
\eqref{eq:double-Gauss-derivative} express the curvature terms
using only \(h\) and \(\nabla h\).

Finally, \(\lambda_1=\lambda_2\) and \(\sum_r h_{rrijk}=0\) reduce
\eqref{eq:double-third-newton-expansion} to
\begin{equation}\label{eq:double-third-determinant}
\begin{aligned}
 \lambda_1(\lambda_1-\lambda_3)h_{33ijk}
  &={}\sum_{r,s}(H-2\lambda_r)
    (h_{rsik}h_{rsj}+h_{rsi}h_{rsjk}+h_{rsk}h_{rsij})\\
  &\quad-2\sum_{r,s,t}h_{rsi}h_{stj}h_{trk}.
\end{aligned}
\end{equation}
These formulas remove all third derivatives from the weighted
sum of \eqref{eq:double-hessian-contraction}.
The sum of the three identities in
\eqref{eq:double-laplacian-first-derivative} determines
\(\sum_l h_{ijkll}\). We commute \(h_{ijk33}\) as above and
use \eqref{eq:double-third-determinant} to replace \(h_{33ijk}\).

Using \eqref{eq:double-second-components}, introduce the variables
\begin{equation}\label{eq:double-local-variables}
 \xi=\frac{h_{2223}-3h_{1123}}{4h_{111}}
     =\frac{h_{2223}}{h_{111}}
      -\frac{3\lambda_3h_{123}}{2\lambda_1(\lambda_1-\lambda_3)},\qquad \zeta=\frac{h_{113}^2+h_{123}^2}{\lambda_1^2}\ge0.
\end{equation}
The terms quadratic in the second derivatives in the weighted
sum of \eqref{eq:double-hessian-contraction} are
\[
 \frac{1}{4\lambda_1^5}\left[
 \lambda_3^2\sum_{i,j,k}(H-2\lambda_i)(h_{ijk1}^2+h_{ijk2}^2)
 +4\lambda_1^2\sum_{i,j,k}(H-2\lambda_i)h_{ijk3}^2
 \right].
\]
Substitute
\eqref{eq:double-table-first}--\eqref{eq:double-second-components}
and apply \eqref{eq:double-first-derivative-size}.
The quadratic term becomes
\[
\begin{aligned}
 -\alpha\xi^2&=\frac{\xi^2}{4\lambda_1^5}
 \left[
 \bigl(2\lambda_3H^2(h_{113}^2+h_{123}^2)+4H\lambda_3^2h_{111}^2\bigr)
 +16\lambda_1^2\lambda_3h_{111}^2
 \right]\\
 &=-\xi^2\left[
 \frac{(1+\lambda_1\lambda_3)(\lambda_1-\lambda_3)^2
       \bigl[(\lambda_1+\lambda_3)^2+3\lambda_1^2\bigr]}{2\lambda_1^4}
 +\frac{2H}{\lambda_1}\zeta
 \right].
\end{aligned}
\]
For fixed first derivatives, \eqref{eq:B-Simons-tensor} and
\eqref{eq:double-second-components} imply that
\[
 \lambda_3^2\sum_l h_{ijll}+(4\lambda_1^2-\lambda_3^2)h_{ij33}
\]
does not depend on \(\xi\). The left-hand side of
\eqref{eq:double-weighted-hessian} is independent of it as well.
At \(\xi=0\), we have \(h_{2223}=3h_{1123}\).
Evaluating
\eqref{eq:double-table-first}--\eqref{eq:double-second-components}
at this value gives the coefficient of \(\xi\) in the squares,
before division by \(4\lambda_1^5\):
\[
\begin{aligned}
 &2H\lambda_3^2\left.
  \bigl[h_{123}(h_{1111}-3h_{1122})+4h_{113}h_{1112}\bigr]\right|_{\xi=0}\\
 &\qquad=\frac{2H\lambda_3(4\lambda_1^2-2\lambda_1\lambda_3+\lambda_3^2)}
         {\lambda_1(\lambda_1-\lambda_3)}
          h_{123}(3h_{113}^2-h_{123}^2).
\end{aligned}
\]
After division by \(4\lambda_1^5\), denote the coefficient of
\(\xi\) by \(\beta\). The terms \(h_{ijk}h_{ijkll}\),
\(h_{ijkl}^2\) and \(h_{ijl}h_{irsl}h_{jrs}\) in
\eqref{eq:double-hessian-contraction} contribute, respectively,
\begin{equation}\label{eq:double-linear-coefficients}
\medmuskip=2mu \thickmuskip=3mu
\begin{aligned}
 \beta&=\frac{Hh_{123}(3h_{113}^2-h_{123}^2)}
                   {2\lambda_1^6(\lambda_1-\lambda_3)}\bigl[H(4\lambda_1^2-\lambda_3^2)
       +\lambda_3(4\lambda_1^2-2\lambda_1\lambda_3+\lambda_3^2)
       -4\lambda_1\lambda_3(\lambda_1-\lambda_3)\bigr]\\
 &=\frac{2H^2h_{123}(3h_{113}^2-h_{123}^2)}
               {\lambda_1^4(\lambda_1-\lambda_3)}.
\end{aligned}
\end{equation}
For the constant term, use \eqref{eq:double-first-derivative-size}
and \eqref{eq:double-weighted-hessian}. The weighted sum of
\eqref{eq:double-hessian-contraction} therefore gives
\begin{equation}\label{eq:double-reduced-scalar}
 0=-\alpha \xi^2+\beta \xi
   +\left(c_2-\frac{H^3}{2\lambda_1(\lambda_1-\lambda_3)^2}\right)\zeta^2
   +c_1\zeta+c_0,
\end{equation}
with coefficients
\begingroup
\medmuskip=2mu \thickmuskip=3mu
\begin{align}
 c_2={}&-4+\frac{H^3}{2\lambda_1(\lambda_1-\lambda_3)^2}
 -\frac{\lambda_3^3(4\lambda_1+\lambda_3)^2}
        {8\lambda_1^3(\lambda_1-\lambda_3)^2},\label{eq:double-coefficient-two}\\
 c_1={}&-2-\frac{H}{8\lambda_1}
 \left(24-\frac{24\lambda_3}{\lambda_1}
          +\frac{18\lambda_3^2}{\lambda_1^2}
          -\frac{3\lambda_3^3}{\lambda_1^3}\right)-\frac{\lambda_3^2}{8}
 \left[26\left(4-\frac{\lambda_3^2}{\lambda_1^2}\right)
          -\frac{12\lambda_3}{\lambda_1}
          -\frac{5\lambda_3^3}{\lambda_1^3}\right],
 \label{eq:double-coefficient-one}
\end{align}
\endgroup
\begin{equation}\label{eq:double-coefficient-zero}
\begin{aligned}
 c_0={}&\frac{\lambda_3(\lambda_1-\lambda_3)^2}{\lambda_1^3}
                (1+\lambda_1\lambda_3)\\
 &-\frac{(\lambda_1-\lambda_3)^2(1+\lambda_1\lambda_3)}{8\lambda_1^2}
 \left[\begin{aligned}
 &\frac{\lambda_3^2}{\lambda_1^2}
             \left(26-\frac{3\lambda_3}{\lambda_1}\right)
   +8\left(2+\frac{\lambda_3}{\lambda_1}\right)
       (2+3\lambda_1\lambda_3)\\
 &+\lambda_3^2\left(12-\frac{6\lambda_3}{\lambda_1}
      -\frac{5\lambda_3}{\lambda_1}
           \left(2+\frac{\lambda_3}{\lambda_1}\right)\right)
 \end{aligned}\right].
\end{aligned}
\end{equation}

\smallskip\noindent\emph{Signs of the coefficients.}
We first eliminate the linear term by completing the square.
Since \(H<0\), \(\lambda_1<0\) and \(1+\lambda_1\lambda_3>0\), we have
\begin{equation}\label{eq:double-positive-alpha}
 \alpha>\frac{2H}{\lambda_1}\zeta\ge0.
\end{equation}
To remove \(\xi\) from \eqref{eq:double-reduced-scalar}, it remains
to bound \(\beta^2\) in terms of \(\zeta\).
We use the factorization
\begin{equation}\label{eq:double-cubic-factorization}
 (h_{113}^2+h_{123}^2)^3-h_{123}^2(3h_{113}^2-h_{123}^2)^2
 =h_{113}^2(h_{113}^2-3h_{123}^2)^2\ge0.
\end{equation}
Combining \eqref{eq:double-local-variables},
\eqref{eq:double-linear-coefficients} and
\eqref{eq:double-positive-alpha}--\eqref{eq:double-cubic-factorization} gives
\begin{equation}\label{eq:double-beta-bound}
 \beta^2
 \le\frac{4H^4\zeta^3}{\lambda_1^2(\lambda_1-\lambda_3)^2}
 \le 4\alpha\,\frac{H^3\zeta^2}{2\lambda_1(\lambda_1-\lambda_3)^2}.
\end{equation}
Completing the square therefore gives, for every \(\zeta\ge0\),
\begin{equation}\label{eq:double-completing-square-bound}
 -\alpha\xi^2+\beta\xi
 =-\alpha\left(\xi-\frac{\beta}{2\alpha}\right)^2
    +\frac{\beta^2}{4\alpha}
 \le\frac{H^3\zeta^2}{2\lambda_1(\lambda_1-\lambda_3)^2}.
\end{equation}
It follows from \eqref{eq:double-reduced-scalar} that
\begin{equation}\label{eq:double-polynomial-nonnegative}
 0\le c_2\zeta^2+c_1\zeta+c_0.
\end{equation}

We now show that all three coefficients are negative.
The bound \(0<-\lambda_3/\lambda_1<2\) implies
\[
 0<\frac H{\lambda_1}<2,\qquad
 2<\frac{4\lambda_1+\lambda_3}{\lambda_1}<4.
\]
Using these inequalities in \eqref{eq:double-coefficient-two}, we find
\begin{equation}\label{eq:double-coefficient-two-bound}
 c_2<-4+\frac{4(\lambda_1^2+\lambda_3^2)}{(\lambda_1-\lambda_3)^2}
 =\frac{8\lambda_1\lambda_3}{(\lambda_1-\lambda_3)^2}<0.
\end{equation}

Both bracketed expressions in \eqref{eq:double-coefficient-one}
are positive. Since \(H/\lambda_1>0\), this gives
\begin{equation}\label{eq:double-coefficient-one-bound}
c_1<-2<0.
\end{equation}

For the constant coefficient, use \(0<-\lambda_3/\lambda_1<2\)
and \(0<-\lambda_1\lambda_3<2/3\).
Each of the three terms in the bracket in
\eqref{eq:double-coefficient-zero} is then positive. Consequently,
\[
 c_0<\frac{\lambda_3(\lambda_1-\lambda_3)^2}{\lambda_1^3}
            (1+\lambda_1\lambda_3)<0.
\]
Together with \eqref{eq:double-coefficient-two-bound} and
\eqref{eq:double-coefficient-one-bound},
\eqref{eq:double-polynomial-nonnegative} gives
\begin{equation}\label{eq:double-short-contradiction}
 0\le c_2\zeta^2+c_1\zeta+c_0<0,
\end{equation}
a contradiction. Thus no two principal curvatures can coincide.
\end{proof}

\section{Compatibility at critical points of \texorpdfstring{\(S\)}{S}}
\label{sec:critical-data}

Throughout this section, \(H<0<K\) are constant and \(\rho=-K/H\).
We derive two compatibility equations at a critical point of \(S\)
where the principal curvatures are distinct.

\subsection{Identities at a critical point}
\label{subsec:exact-gradient-identity}

We begin with an identity valid wherever the principal curvatures
are distinct. Its first two derivatives give the required identities
at a critical point of \(S\).

\begin{lemma}\label{lem:exact-gradient-identity}
Suppose that \(H,K\) are constant with \(H<0<K\), and set
\(\rho=-K/H\). At any point where the principal curvatures are
distinct, we have
\begin{equation}\label{eq:exact-gradient-identity}
 |\nabla h|^2=\frac32(1+6\rho)S
 -\frac32(1+2\rho)H^2-27\rho
 +\sum_i\frac{\lambda_i^2+3\rho}{F'(\lambda_i)^2}S_i^2.
\end{equation}
Each coefficient of \(S_i^2\) is positive:
\[
 \frac{\lambda_i^2+3\rho}{F'(\lambda_i)^2}>0.
\]
At a critical point of \(S\) with distinct principal curvatures,
\begin{align}
 \nabla|\nabla h|^2&=0,\label{eq:critical-gradient-C}\\
 (\nabla^2|\nabla h|^2)_{jk}  &={}\frac32(1+6\rho)S_{jk}
  +2\sum_i\frac{\lambda_i^2+3\rho}{F'(\lambda_i)^2}
       S_{ij}S_{ik}.
 \label{eq:critical-Hessian-C}
\end{align}
\end{lemma}

\begin{proof}
The Codazzi equation \eqref{eq:full-Codazzi} and
\eqref{eq:B-dlambda} give
\begin{equation}\label{eq:gradient-component-count}
\begin{aligned}
 |\nabla h|^2
 &=6h_{123}^2+\sum_i h_{iii}^2+3\sum_{i\ne k}h_{iik}^2
  =6h_{123}^2+3\sum_{i,k}h_{iik}^2-2\sum_i h_{iii}^2\\
 &=6h_{123}^2+\sum_k\left(
     \frac34\sum_i\frac{\lambda_i^2}{F'(\lambda_i)^2}
     -\frac{\lambda_k^2}{2F'(\lambda_k)^2}\right)S_k^2.
\end{aligned}
\end{equation}
To eliminate \(h_{123}^2\) from \eqref{eq:gradient-component-count},
we use the fact that \(K\) is nonzero and constant:
\begin{equation}\label{eq:weighted-log-determinant}
 0=\Delta\log|K|
  =\sum_i\frac{(\Delta h)_{ii}}{\lambda_i}
    -\sum_{i,j,k}\frac{h_{ijk}^2}{\lambda_i\lambda_j}.
\end{equation}
By \eqref{eq:B-Simons-tensor} and \eqref{eq:full-Codazzi},
\[
\begin{aligned}
 \sum_i\frac{(\Delta h)_{ii}}{\lambda_i}
 &=3(3-S)+H^2-\frac{H(H^2-S)}{2K},\\
 \sum_{i,j,k}\frac{h_{ijk}^2}{\lambda_i\lambda_j}
 &=\frac{2H}{K}h_{123}^2+\sum_{i,k}\frac{h_{iik}^2}{\lambda_i^2}
      +2\sum_{i\ne k}\frac{h_{iik}^2}{\lambda_i\lambda_k}.
\end{aligned}
\]
Insert these two expressions and \eqref{eq:B-dlambda} into
\eqref{eq:weighted-log-determinant}. Multiplication by \(2K\) gives
\begin{equation}\label{eq:full-t-square}
\begin{aligned}
 4Hh_{123}^2={}&(H-6K)S-H^3+2KH^2+18K\\
 &-\frac K2\sum_k\left(
   \sum_i\frac1{F'(\lambda_i)^2}
   +\frac2{\lambda_k}\sum_{i\ne k}\frac{\lambda_i}{F'(\lambda_i)^2}
 \right)S_k^2.
\end{aligned}
\end{equation}
For distinct indices \(i,j,k\), we use the identities
\[
 H\lambda_i^2-K-\frac{2K\lambda_i}{\lambda_k}
 =\lambda_i(\lambda_i+\lambda_k)(\lambda_i-\lambda_j),
\]
\[
 (\lambda_k+\lambda_i)\lambda_i(\lambda_k-\lambda_j)^2
 -(\lambda_k+\lambda_j)\lambda_j(\lambda_k-\lambda_i)^2
 =(\lambda_i-\lambda_j)(H\lambda_k^2-3K).
\]
Together with \eqref{eq:B-characteristic-poly} and \(\rho=-K/H\),
these identities yield
\begin{equation}\label{eq:positive-coefficient-simplification}
 \sum_{i\ne k}\frac{\lambda_i^2+\rho+2\rho\lambda_i/\lambda_k}{F'(\lambda_i)^2}
 =\frac1H\sum_{i\ne k}\frac{\lambda_i(\lambda_i+\lambda_k)}
                          {(\lambda_i-\lambda_k)F'(\lambda_i)}
 =\frac{\lambda_k^2+3\rho}{F'(\lambda_k)^2}.
\end{equation}
Insert \eqref{eq:full-t-square} into \eqref{eq:gradient-component-count}.
The coefficient of \(S_k^2\) becomes
\[
 \frac{\lambda_k^2+3\rho}{4F'(\lambda_k)^2}
 +\frac34\sum_{i\ne k}
       \frac{\lambda_i^2+\rho+2\rho\lambda_i/\lambda_k}{F'(\lambda_i)^2}
 =\frac{\lambda_k^2+3\rho}{F'(\lambda_k)^2}>0.
\]
This proves \eqref{eq:exact-gradient-identity}.

Let \(p\) be a critical point of \(S\) at which the principal
curvatures are distinct. We may therefore choose a smooth local
principal frame \(\{e_1,e_2,e_3\}\), that is, an orthonormal frame
satisfying
\[
 h_{ij}=\lambda_i\delta_{ij}
\]
throughout a neighborhood of \(p\). At \(p\), \(\nabla S=0\)
implies \(e_i(S_k)=S_{ki}\).
Hence
\[
 S_k^2=0,\qquad \nabla(S_k^2)=0,\qquad
 \bigl(\nabla^2(S_k^2)\bigr)_{ij}=2S_{ki}S_{kj}.
\]
The first two derivatives of \eqref{eq:exact-gradient-identity}
at \(p\) give \eqref{eq:critical-gradient-C}
and~\eqref{eq:critical-Hessian-C}.
\end{proof}

We next record the value of \(h_{123}^2\) and a relation among the
\(S_{ii}\). These identities will be used at a local minimum of \(S\).

\begin{lemma}\label{lem:B-second-order}
Suppose that \(H\) and \(K\) are constant with \(H<0<K\).
Let \(p\) be a critical point of \(S\) with distinct principal
curvatures. Then at \(p\) we have
\begin{align}
 4Hh_{123}^2
 &=(H-6K)S-H^3+2KH^2+18K,\label{eq:B-t2-identity}\\
 \frac12\Delta S
 &=-S^2+\left(3+\frac32H^2\right)S
   -\frac12H^4-H^2+3HK+6h_{123}^2.
 \label{eq:B-lapS-identity}
\end{align}
For distinct \(i,j,k\),
\begin{equation}\label{eq:B-Hessian-corrected-Cartan}
 \frac{\lambda_i}{2F'(\lambda_i)}S_{jj}
 -\frac{\lambda_j}{2F'(\lambda_j)}S_{ii}
 =(\lambda_i-\lambda_j)
      \left(1+\lambda_i\lambda_j-\frac{2h_{123}^2}{F'(\lambda_k)}\right).
\end{equation}
\end{lemma}

\begin{proof}
Since \(\nabla S=0\), \eqref{eq:full-t-square} gives
\eqref{eq:B-t2-identity}. To obtain \eqref{eq:B-lapS-identity},
substitute \eqref{eq:intro-f3} and \eqref{eq:B-gradA-t} into
\eqref{eq:contracted-Simons}. Finally,
\eqref{eq:B-mixed-eigenvalue-Hessian} and \eqref{eq:B-Ricci-U}
give \eqref{eq:B-Hessian-corrected-Cartan}.
\end{proof}

\subsection{Second covariant derivatives}

We follow the argument of Peng and
Terng~\cite[proof of Theorem~B, Step~3]{PengTerng1983}.
The nine components \(h_{iijj}\) depend on one parameter,
as do the \(S_{ii}\).

\begin{proposition}\label{prop:second-order-reconstruction}
Suppose that \(H,K\) are constant with \(H<0<K\).
Let \(p\) be a critical point of \(S\) with three distinct principal
curvatures. Then there exists a unique \(Z\in\mathbb R\) such that
at \(p\)
\begin{equation}\label{eq:B-second-order-common-value}
 h_{iijj}
 =\lambda_j\left(\lambda_i^2-1+\frac{3-S}{H}\lambda_i\right)
 +Z\frac{\lambda_i\lambda_j}{F'(\lambda_i)F'(\lambda_j)}.
\end{equation}
\end{proposition}

\begin{proof}
The function \(H\) is constant, and
\(K/\lambda_i=\lambda_i^2-H\lambda_i+(H^2-S)/2\).
Thus \eqref{eq:second-newton-expansion},
\eqref{eq:B-diagonal-first-vanish} and \eqref{eq:B-Ricci-U} give
\begin{equation}\label{eq:B-rank-eight-system}
\begin{aligned}
 &\sum_i h_{iijj}=0,\qquad
 \sum_i\frac K{\lambda_i}h_{iijj}
   =\sum_{r,s}(H-\lambda_r-\lambda_s)h_{rsj}^2=2\lambda_jh_{123}^2,\\
 &h_{iijj}-h_{jjii}=(\lambda_i-\lambda_j)(1+\lambda_i\lambda_j)
                      \quad(i<j).
\end{aligned}
\end{equation}

To prove \eqref{eq:B-second-order-common-value}, we first check
that the term independent of \(Z\) is a particular solution.
Summing its columns gives
\[
 \sum_i\lambda_j
 \left(\lambda_i^2-1+\frac{3-S}{H}\lambda_i\right)
 =\lambda_j\bigl[S-3+(3-S)\bigr]=0.
\]
For the weighted column sums, \eqref{eq:B-t2-identity} gives
\begin{align*}
 \sum_i\frac K{\lambda_i}\lambda_j
 \left(\lambda_i^2-1+\frac{3-S}{H}\lambda_i\right)
 &=\lambda_j\left[KH-\frac{H^2-S}{2}
                              +\frac{3K(3-S)}H\right]\\
 &=\frac{\lambda_j}{2}
       \bigl[(1+6\rho)S-(1+2\rho)H^2-18\rho\bigr]
 =2\lambda_jh_{123}^{2}.
\end{align*}
The last relation in \eqref{eq:B-rank-eight-system} follows from
\[
\lambda_j\left(\lambda_i^2-1+\frac{3-S}{H}\lambda_i\right)
 -\lambda_i\left(\lambda_j^2-1+\frac{3-S}{H}\lambda_j\right)
 =(\lambda_i-\lambda_j)(1+\lambda_i\lambda_j).
\]
Subtract this particular solution and set
\begin{equation}\label{eq:homogeneous-residual}
 b_{ij}
 =h_{iijj}
 -\lambda_j\left(\lambda_i^2-1+\frac{3-S}{H}\lambda_i\right).
\end{equation}
Then \eqref{eq:B-rank-eight-system} becomes
\begin{equation}\label{eq:homogeneous-constraints}
 \sum_i b_{ij}=0,\qquad
 \sum_i\frac K{\lambda_i}b_{ij}=0,\qquad
 b_{ij}=b_{ji}.
\end{equation}
Since the principal curvatures are distinct and nonzero,
\eqref{eq:B-reconstruction-Lagrange} gives
\begin{equation}\label{eq:homogeneous-column-kernel}
 \ker\begin{pmatrix}
  1&1&1\\
  K/\lambda_1&K/\lambda_2&K/\lambda_3
 \end{pmatrix}
 =
 \operatorname{Span}\left\{
 \begin{pmatrix}
  \lambda_1/F'(\lambda_1)\\
  \lambda_2/F'(\lambda_2)\\
  \lambda_3/F'(\lambda_3)
 \end{pmatrix}\right\}.
\end{equation}
By \eqref{eq:homogeneous-column-kernel}, for fixed \(j\), the expression
\[
 \frac{F'(\lambda_i)F'(\lambda_j)}{\lambda_i\lambda_j}\,b_{ij}
\]
does not depend on \(i\). Symmetry makes it independent of \(j\)
as well. Denote the common value by \(Z\). Then
\begin{equation}\label{eq:homogeneous-solution}
 b_{ij}=Z\frac{\lambda_i\lambda_j}{F'(\lambda_i)F'(\lambda_j)}.
\end{equation}
Conversely, \eqref{eq:B-reconstruction-Lagrange} shows that
\eqref{eq:homogeneous-solution} solves \eqref{eq:homogeneous-constraints}
for every \(Z\in\mathbb R\). Hence \eqref{eq:B-rank-eight-system}
has rank \(9-1=8\). Equation~\eqref{eq:homogeneous-residual} now gives
\eqref{eq:B-second-order-common-value}, with \(Z\) uniquely determined.
\end{proof}

Take \(j=i\) in \eqref{eq:B-second-order-common-value}
and \(k=l=i\) in \eqref{eq:B-mixed-eigenvalue-Hessian}.
Equation~\eqref{eq:B-diagonal-first-vanish} then gives
\begin{equation}\label{eq:B-Z-Hessian}
 S_{ii}
 =2F'(\lambda_i)
     \left(\lambda_i^2-1+\frac{3-S}{H}\lambda_i\right)
   +2Z\frac{\lambda_i}{F'(\lambda_i)}.
\end{equation}
Multiply \eqref{eq:B-Z-Hessian} by \(\lambda_i\) and sum over \(i\).
The identities in \eqref{eq:B-reconstruction-Lagrange} give
\[
 Z=\frac12\operatorname{tr}(A\nabla^2S)
   -\sum_i\lambda_iF'(\lambda_i)
       \left(\lambda_i^2-1+\frac{3-S}{H}\lambda_i\right).
\]
For the rest of this subsection, assume \(h_{123}\ne0\).
Equations~\eqref{eq:critical-gradient-C}
and \eqref{eq:B-diagonal-first-vanish} imply
\[
 0=(\nabla|\nabla h|^2)_l
  =2\sum_{i,j,k}h_{ijk}h_{ijkl}=12h_{123}h_{123l},
 \qquad h_{123l}=0.
\]
For distinct \(i,k,l\), combine
\eqref{eq:full-Gauss}--\eqref{eq:full-Ricci} with
\eqref{eq:B-mixed-eigenvalue-Hessian} to obtain
\[
\begin{aligned}
 h_{ikil}-h_{ikli}&=(\lambda_i-\lambda_k)R_{ikil}=0,\\
 \frac{\lambda_i}{2F'(\lambda_i)}S_{kl}
 &=h_{iikl}=h_{ikil}=h_{ikli}=h_{123i}=0.
\end{aligned}
\]
Since \(\lambda_i/F'(\lambda_i)\ne0\), the Hessian is diagonal:
\begin{equation}\label{eq:critical-Hessian-diagonal}
 S_{kl}=0\quad(k\ne l),\qquad
 \nabla^2S=\operatorname{diag}(S_{11},S_{22},S_{33}).
\end{equation}
Equations~\eqref{eq:B-mixed-eigenvalue-Hessian},
\eqref{eq:full-Ricci} and \eqref{eq:full-Codazzi} also give
\begin{equation}\label{eq:critical-second-derivative-support}
 h_{iiij}=0\quad(i\ne j),\qquad
 h_{iijk}=0\quad(\{i,j,k\}=\{1,2,3\}),\qquad
 h_{123l}=0.
\end{equation}
Combining \eqref{eq:critical-second-derivative-support}
with \eqref{eq:full-Codazzi}, we obtain the norm identity
\begin{equation}\label{eq:B-second-derivative-norm}
 |\nabla^2h|^2
 =\sum_i\left(h_{iiii}^2+3\sum_{j\ne i}h_{jjii}^2\right).
\end{equation}
The case \(h_{123}=0\) is treated in Lemma~\ref{prop:v6-tzero},
where we retain the full Hessian.

\subsection{Compatibility equations}
\label{subsec:third-order-compatibility}

Suppose that \(h_{123}\ne0\) at \(p\).
We derive two equations for \(Z\) by evaluating
\((\nabla^2|\nabla h|^2)_{ii}\) in two ways.
Differentiate \(|\nabla h|^2\) twice. By
\eqref{eq:B-diagonal-first-vanish}, \eqref{eq:critical-Hessian-diagonal}
and \eqref{eq:critical-second-derivative-support}, we have
\begin{equation}\label{eq:two-hessians}
\begin{aligned}
 (\nabla^2|\nabla h|^2)_{ii}
 &=2\sum_{j,k,l}\bigl(h_{jkli}^2+h_{jkl}h_{jklii}\bigr)\\
 &=2\left(h_{iiii}^2+3\sum_{j\ne i}h_{jjii}^2\right)
        +12h_{123}h_{123ii}\\
 &=\frac32(1+6\rho)S_{ii}
      +2\frac{\lambda_i^2+3\rho}{F'(\lambda_i)^2}S_{ii}^2,
\end{aligned}
\end{equation}
where the last equality follows from \eqref{eq:critical-Hessian-C}.
To eliminate the third derivatives, we evaluate
\[
 \sum_i h_{123ii}
 \qquad\text{and}\qquad
 \sum_i\frac K{\lambda_i}h_{123ii}
\]
by taking the third derivatives of \(H\) and \(K\), respectively.
For distinct \(i,j,k\), insert \eqref{eq:full-Gauss} into
\eqref{eq:double-differentiated-Ricci}--\eqref{eq:double-Gauss-derivative}.
The Codazzi equation \eqref{eq:full-Codazzi} then gives
\[
\begin{aligned}
 h_{iijki}-h_{ijkii}
   &=(\lambda_i^2-\lambda_i\lambda_j-\lambda_i\lambda_k-1)h_{123},\\
 h_{iijik}-h_{iijki}&=-2(1+\lambda_i\lambda_k)h_{123},\\
 h_{iiijk}-h_{iijik}&=-2(1+\lambda_i\lambda_j)h_{123}.
\end{aligned}
\]
Take the linear combination of these identities with coefficients
\(3,2,1\), respectively. This gives
\[
 h_{iijki}+h_{iijik}+h_{iiijk}
 =3h_{123ii}+(3\lambda_i^2-5\lambda_i\lambda_j-7\lambda_i\lambda_k-9)h_{123}.
\]
Interchange \(j\) and \(k\), add the resulting identity to the one
above, and divide by \(6\). Using \(\lambda_j+\lambda_k=H-\lambda_i\),
we find
\begin{equation}\label{note:commute}
 \frac16\sum_{\{j,k,l\}=\{1,2,3\}}h_{iijkl}
 =h_{123ii}+(3\lambda_i^2-2H\lambda_i-3)h_{123}.
\end{equation}
The constancy of \(H\) now determines the first sum.
Sum \eqref{note:commute} over \(i\) and use
\(\sum_i h_{iijkl}=(\nabla^3H)_{jkl}=0\) to obtain
\begin{equation}\label{note:trace-v}
 \sum_i h_{123ii}=(9+2H^2-3S)h_{123}.
\end{equation}
For the weighted sum, average \eqref{eq:double-third-newton-expansion}
over the same six orders. Since \(\sum_i h_{iijkl}=0\),
\[
 \sum_i(\lambda_i^2-H\lambda_i)h_{iijkl}
 =\sum_i\frac K{\lambda_i}h_{iijkl}.
\]
Move all terms in \eqref{eq:double-third-newton-expansion} to the left.
For \(i<j\), let \(k\) be the remaining index. Then
\((2\lambda_i-H)+(2\lambda_j-H)=-2\lambda_k\).
Equations~\eqref{eq:B-diagonal-first-vanish} and \eqref{eq:full-Codazzi}
reduce the mixed terms for this pair and the cubic term to
\[
\begin{aligned}
 -2\lambda_k h_{123}\frac{h_{ijij}+h_{ijji}}{2}
   &=-\lambda_k h_{123}(h_{iijj}+h_{jjii}),\\
 2\sum_{r,s,t}h_{rs1}h_{st2}h_{tr3}&=2h_{123}^3.
\end{aligned}
\]
Substitution of \eqref{note:commute} now gives
\[
 0=\sum_i\frac K{\lambda_i}
   \bigl[h_{123ii}+(3\lambda_i^2-2H\lambda_i-3)h_{123}\bigr]
   -h_{123}\sum_{i<j}\lambda_k(h_{iijj}+h_{jjii})+2h_{123}^3.
\]
Since
\[
 \sum_i\frac K{\lambda_i}(3\lambda_i^2-2H\lambda_i-3)
 =-3HK-\frac32(H^2-S),
\]
we obtain
\begin{equation}\label{note:weighted-v}
 \sum_i\frac K{\lambda_i}h_{123ii}
 =\Bigl[3HK+\frac32(H^2-S)
 +\sum_{i<j}\lambda_k(h_{iijj}+h_{jjii})
 -2h_{123}^2\Bigr]h_{123}.
\end{equation}

In \eqref{eq:two-hessians}, take the difference between the last
expression and the one containing \(h_{123ii}\).
Multiply by \(2\), then sum over \(i\) with weights \(1\) and
\(K/\lambda_i\), respectively. Substituting \eqref{note:trace-v}
and \eqref{note:weighted-v} gives the two compatibility equations
\begin{equation}\label{eq:critical-compatibility-one}
\begin{aligned}
 0={}&3(1+6\rho)\Delta S
   +4\sum_i\frac{\lambda_i^2+3\rho}{F'(\lambda_i)^2}S_{ii}^2\\
   &-4\sum_i\left(h_{iiii}^2+3\sum_{j\ne i}h_{jjii}^2\right)
        -24h_{123}^2(9+2H^2-3S),
\end{aligned}
\end{equation}
\begin{equation}\label{eq:critical-compatibility-two}
\begin{aligned}
 0={}&3(1+6\rho)\sum_i\frac K{\lambda_i}S_{ii}+4\sum_i\frac K{\lambda_i}
   \left[\frac{\lambda_i^2+3\rho}{F'(\lambda_i)^2}S_{ii}^2
       -(h_{iiii})^2-3\sum_{j\ne i}(h_{jjii})^2\right]\\
 &-24h_{123}^{2}\left[3HK+\frac32(H^2-S)
       +\sum_{i<j}\lambda_k(h_{iijj}+h_{jjii})-2h_{123}^{2}\right].
\end{aligned}
\end{equation}
Alternatively, \eqref{eq:critical-compatibility-one} follows by
tracing \eqref{eq:critical-Hessian-C} and using
\eqref{eq:CMC-Peng-Terng}, \eqref{eq:critical-Hessian-diagonal}
and \eqref{eq:B-second-derivative-norm}.

Substitution of \eqref{eq:B-t2-identity},
\eqref{eq:B-second-order-common-value} and \eqref{eq:B-Z-Hessian}
into \eqref{eq:critical-compatibility-one} and
\eqref{eq:critical-compatibility-two} gives two polynomial equations
in \(Z\). Each has degree at most two. Their coefficients depend
only on the principal curvatures. In Section~\ref{sec:minimum-proof},
we impose the additional hypothesis \(0<\rho<1/3\) and show that
these equations cannot hold at a local minimum of \(S\).

\section{The sharp lower bound}
\label{sec:minimum-proof}

The key step is to exclude a local minimum of \(S\) when \(H/K<-3\).

\begin{proposition}\label{prop:minimum-obstruction}
Let \(x:M^3\to\mathbb S^4\) be an immersed hypersurface with constant
\(H<0<K\), and suppose that \(0<\rho=-K/H<1/3\).
Then \(S\) cannot have a local minimum at which the principal
curvatures are distinct.
\end{proposition}

The proof has two parts. At such a minimum, we first show that
\(\nabla h=0\). We then exclude this possibility using only \(\rho>0\).

\begingroup
\newcommand{\ZeroProofHessian}{\nabla^2S}
\newcommand{\ZeroProofShift}{\left(KA^{-1}+3\rho I\right)}
\newcommand{\ZeroProofPositive}{\rho(S+9\rho)}
\newcommand{\ZeroProofGaps}{\prod_{r<s}(\lambda_r-\lambda_s)^2}
\newcommand{\ZeroProofFactor}{\frac{1+6\rho}{2}\ZeroProofGaps}
\newcommand{\ZeroProofColumn}{\left(K\begin{pmatrix}
 [A^{-1},\nabla^2S]_{32}\\
 [A^{-1},\nabla^2S]_{13}\\
 [A^{-1},\nabla^2S]_{21}
 \end{pmatrix}\right)}

\subsection{The case \texorpdfstring{\(\nabla h\ne0\)}{nabla h nonzero}}

Assume \(0<\rho<1/3\). At a local minimum, \(\nabla^2 S\ge0\).
We show that this condition contradicts
\eqref{eq:critical-compatibility-one} and
\eqref{eq:critical-compatibility-two} if \(\nabla h\ne0\).

\begin{lemma}\label{prop:simple-nondegenerate-minimum}
Suppose that a hypersurface of \(\mathbb S^4\) has constant
\(H<0<K\), with \(\rho=-K/H\) and \(0<\rho<1/3\).
Then \(\nabla h=0\) at every local minimum of \(S\) with distinct
principal curvatures.
\end{lemma}

\begin{proof}
Let \(p\) be such a minimum. Order the principal curvatures so that
\(\lambda_1<\lambda_2<0<\lambda_3\).
At \(p\), we have \(\nabla S=0\) and \(S_{ii}\ge0\). Put
\[
 C=H^2+4-S+6\rho.
\]
We first obtain a weighted trace of the Hessian.
Multiply \eqref{eq:B-Hessian-corrected-Cartan} by
\(2(\lambda_i+\lambda_j)/[H(\lambda_i-\lambda_j)]\).
Sum over \(i<j\), taking \(k\) complementary to \(i,j\).
Equation~\eqref{eq:B-reconstruction-Lagrange} gives
\(\sum_k(H-\lambda_k)/F'(\lambda_k)=0\), so the terms in \(h_{123}^2\)
cancel. The right-hand side is
\[
 \frac2H\sum_{i<j}(\lambda_i+\lambda_j)(1+\lambda_i\lambda_j)
 =4+H^2-S-\frac{6K}{H}=C.
\]
Equation~\eqref{eq:positive-coefficient-simplification} identifies
the coefficient of \(S_{ii}\) on the left as
\[
 \frac1H\sum_{j\ne i}
 \frac{\lambda_j(\lambda_i+\lambda_j)}{(\lambda_j-\lambda_i)F'(\lambda_j)}
 =\frac{\lambda_i^2+3\rho}{F'(\lambda_i)^2}.
\]
Consequently,
\begin{equation}\label{eq:minimum-C}
 C=\sum_i\frac{\lambda_i^2+3\rho}{F'(\lambda_i)^2}S_{ii}\ge0.
\end{equation}
If \(C=0\), positivity of the weights gives \(S_{ii}=0\) for every
\(i\). Equations~\eqref{eq:B-Hessian-corrected-Cartan}
and~\eqref{eq:B-reconstruction-Lagrange} would then imply
\[
 H+3K
 =\sum_{i<j}\lambda_k(1+\lambda_i\lambda_j)
 =2h_{123}^2\sum_k\frac{\lambda_k}{F'(\lambda_k)}=0.
\]
But \(H+3K=H(1-3\rho)<0\). Hence \(C>0\).

Suppose now that \(\nabla h\ne0\). Then \(h_{123}\ne0\) by
Lemma~\ref{lem:B-first-order}. Introduce the normalization
\begin{equation}\label{eq:root-normalization}
 d=S-H^2,\qquad
 w=\frac{HZ}{\prod_{i<j}(\lambda_i-\lambda_j)^2}.
\end{equation}
The inequality \(C>0\) gives \(d<4+6\rho<6\).
Substitute \eqref{eq:root-normalization} into
\eqref{eq:B-Z-Hessian} with \(i=3\). Since \(F(\lambda_3)=0\), we obtain
\begin{equation}\label{eq:root-w-below-one}
\begin{aligned}
 0\ge \frac{HS_{33}}{2\lambda_3F'(\lambda_3)}
 &=H\left(\lambda_3-\frac1{\lambda_3}\right)+3-S
       +w(\lambda_1-\lambda_2)^2\\
 &=(w-1)(\lambda_1-\lambda_2)^2+3-\frac d2-\frac{H+3K}{\lambda_3}.
\end{aligned}
\end{equation}
Here \(F'(\lambda_3)>0\). The last two terms have positive sum,
since \(d<6\) and \(H+3K<0\). Therefore \(w<1\).

We next rewrite the compatibility equations in these variables.
By \eqref{eq:B-characteristic-poly} and \(K=-\rho H\),
\[
 F(t)=t^3-Ht^2-\frac d2t+\rho H,
 \qquad
 \sum_{i<j}\lambda_i\lambda_j=-\frac d2.
\]
Equation~\eqref{eq:B-t2-identity} also gives
\[
 h_{123}^2
 =\rho H^2+\frac14(1+6\rho)d-\frac92\rho.
\]

For distinct \(i,j,k\), the squared differences satisfy
\[
 \frac{\prod_{r<s}(\lambda_r-\lambda_s)^2}{F'(\lambda_i)^2}
 =(\lambda_j-\lambda_k)^2,\qquad
 \frac{\prod_{r<s}(\lambda_r-\lambda_s)^2}{F'(\lambda_i)F'(\lambda_j)}
 =-F'(\lambda_k).
\]
Insert \eqref{eq:root-normalization} into
\eqref{eq:B-second-order-common-value} and \eqref{eq:B-Z-Hessian} to obtain
\[
\begin{aligned}
 \frac{HS_{ii}}{2F'(\lambda_i)}
 &=\frac{Hh_{iiii}}{\lambda_i}
   =H(\lambda_i^2-1)+(3-S)\lambda_i+w\lambda_i(\lambda_j-\lambda_k)^2,\\
 Hh_{iijj}
 &=H\lambda_j(\lambda_i^2-1)+(3-S)\lambda_i\lambda_j
       -w\lambda_i\lambda_jF'(\lambda_k)
       \qquad(i\ne j).
\end{aligned}
\]
Substitute these expressions and \(h_{123}^2\) into
\eqref{eq:critical-compatibility-one} and \eqref{eq:critical-compatibility-two}.
Let \(P(w)\) and \(Q(w)\) denote the resulting right-hand sides,
multiplied respectively by \(H^2/6\) and \(1/6\). They satisfy
\begin{equation}\label{eq:root-common-equations}
 P(w)=Q(w)=0.
\end{equation}
To contradict \eqref{eq:root-common-equations}, we shall prove
\[
\begin{aligned}
 P(w)&>0 &&\text{if }d\le18\rho,\\
 P(w)+\frac{H^2}{3\rho}Q(w)&>0
     &&\text{if }18\rho<d<4+6\rho\text{ and }w<1.
\end{aligned}
\]
The sums are symmetric in the principal curvatures. We therefore
express \(P\) and \(Q\) as polynomials in \(H^2\), with coefficients
depending only on \(d,\rho,w\).

Begin with the sum involving \(h_{iijj}+h_{jjii}\) in
\eqref{eq:critical-compatibility-two}. For \(i\ne j\), let \(k\) be
the remaining index. The identities \(\sum_i1/\lambda_i=-d/(2K)\)
and \(\sum_i F'(\lambda_i)=(3S-H^2)/2\) give
\[
\begin{aligned}
 H\sum_{i<j}\lambda_k(h_{iijj}+h_{jjii})
 &=K\sum_{i\ne j}\left[H\left(\lambda_i-\frac1{\lambda_i}\right)
             +3-S-wF'(\lambda_k)\right]\\
 &=Hd+K\left[18-4H^2-6d-(3S-H^2)w\right].
\end{aligned}
\]
Fix \(i\) and let \(j,k\) be the remaining indices.
Subtract the expressions above for \(Hh_{jjii}\) and \(Hh_{kkii}\).
Together with \(h_{jjii}+h_{kkii}=-h_{iiii}\), from
\eqref{eq:B-rank-eight-system}, this gives
\[
\begin{aligned}
 H(h_{jjii}-h_{kkii})
 &=(\lambda_j-\lambda_k)
 \left[\lambda_i(3-d-H\lambda_i)+w\left(\tfrac d2\lambda_i+3K\right)\right],\\
 h_{iiii}^2+3h_{jjii}^2+3h_{kkii}^2
 &=\tfrac52 h_{iiii}^2+\tfrac32(h_{jjii}-h_{kkii})^2.
\end{aligned}
\]
Since \(S_{ii}=2F'(\lambda_i)h_{iiii}/\lambda_i\), the squared terms in
\eqref{eq:critical-compatibility-one} and \eqref{eq:critical-compatibility-two}
become
\[
 \frac{\lambda_i^2+3\rho}{F'(\lambda_i)^2}S_{ii}^2
 -h_{iiii}^2-3(h_{jjii}^2+h_{kkii}^2)
 =\frac32\left[(\lambda_i^2+8\rho)
 \frac{h_{iiii}^2}{\lambda_i^2}-(h_{jjii}-h_{kkii})^2\right].
\]
The respective weights are \(1\) and \(K/\lambda_i\). The identities
\[
 (\lambda_j-\lambda_k)^2=\frac{3S-H^2}{2}-F'(\lambda_i),
 \qquad \frac K{\lambda_i}=\lambda_i^2-H\lambda_i-\frac d2,
\]
turn the summands into polynomials in \(\lambda_i\).
Reduce each to degree at most two by \eqref{eq:B-characteristic-poly}.
Then sum over \(i\), using \(\sum_i\lambda_i=H\) and
\(\sum_i\lambda_i^2=S\). Collecting powers of \(H^2\), we obtain
\begin{equation}\label{eq:root-polynomial-decomposition}
\begin{aligned}
 P(w)&=2\rho d(dw-2d+6)^2+H^2P_1(w)+H^4P_2(w),\\
 Q(w)&=Q_0(w)+H^2Q_1(w)+8\rho^2H^4(1-w).
\end{aligned}
\end{equation}
We shall give \(Q_0,Q_1\) when needed. The coefficients for \(P\) are
\begin{equation}\label{eq:root-P-coefficients}
\begin{aligned}
 P_1(w)={}&2\rho(d^2+108\rho^2)w^2
 +\bigl[(1-6\rho)d^2+4\rho(2-27\rho)d+252\rho^2\bigr]w\\
 &+\frac12\bigl[(16\rho-4)d^2+(204\rho^2-96\rho+11)d
                         +6\rho(37-102\rho)\bigr],\\[3pt]
 P_2(w)={}&16\rho^2w^2+16\rho(1-5\rho)w
 +\frac12\bigl[(6\rho-3)d+92\rho^2-38\rho+12\bigr].
\end{aligned}
\end{equation}

Since \(0<\rho<1/3\), the admissible range splits as follows:
\[
 6\rho<18\rho<4+6\rho,\qquad
 (-\infty,4+6\rho)=(-\infty,6\rho)\cup[6\rho,18\rho]\cup(18\rho,4+6\rho).
\]
For \(d\le18\rho\), set \(\eta=18\rho-d\).
We start with \(6\rho\le d\le18\rho\).
The estimate for \(P_2\) on this interval will also apply when \(d<6\rho\).

\smallskip\noindent\emph{The interval \(6\rho\le d\le18\rho\).}
Use \(\eta+(d-6\rho)=12\rho\) to write \(P_1\) in
\eqref{eq:root-P-coefficients} as a quadratic in \(\eta,d-6\rho\).
Completing squares in \(w\) gives
\begin{equation}\label{eq:positive-d-f1-squares}
\begin{aligned}
 P_1(w)
 ={}&\frac{\eta^2}{72\rho}
 \Bigl[(12\rho w-18\rho+7)^2
       +14(1-3\rho)^2+3\rho+9\Bigr]\\[3pt]
 &+\frac{\eta(d-6\rho)}{216\rho}
 \Bigl[(36\rho w-81\rho+19)^2
       +65+(1-3\rho)(105+99\rho)\Bigr]\\[3pt]
 &+\frac{(d-6\rho)^2}{24\rho}
 \Bigl[(12\rho w-27\rho+5)^2
       +(10-3\rho)(1-3\rho)\Bigr].
\end{aligned}
\end{equation}
Since \(\eta,d-6\rho\ge0\) and \(\eta+(d-6\rho)=12\rho>0\),
\eqref{eq:positive-d-f1-squares} gives
\begin{equation}\label{eq:root-middle-f1-bound}
 P_1(w)\ge
 \frac{\eta^2}{8\rho}
 +\frac{(d-6\rho)^2(10-3\rho)(1-3\rho)}{24\rho}>0.
\end{equation}
Substitute \(d=18\rho-\eta\) into \(P_2\) in
\eqref{eq:root-P-coefficients}. Completing the square in \(w\) yields
\begin{equation}\label{eq:positive-d-f2-square}
 P_2(w)=(4\rho w+2-10\rho)^2
       +\frac32(1-2\rho)\eta+2(1-3\rho) \ge2(1-3\rho)>0.
\end{equation}
Since \(d\ge6\rho>0\), \eqref{eq:root-polynomial-decomposition} gives
\[
 P(w)\ge H^2P_1(w)+H^4P_2(w)>0.
\]

\smallskip\noindent\emph{The range \(d<6\rho\).}
Here \(\eta>12\rho>0\). View \(P\) as a quadratic in \(H^2\),
with \(d,\rho,w\) fixed. Put
\begin{equation}\label{eq:lower-boundary-definition}
L=\frac{18\rho-(1+6\rho)d}{4\rho}.
\end{equation}
Substitution of \(S=H^2+d\) and \(K=-\rho H\) into
\eqref{eq:B-t2-identity} gives
\begin{equation}\label{eq:lower-boundary-gap}
 H^2-L=\frac{h_{123}^2}{\rho}>0,\qquad
 L=3(1-3\rho)+\frac{1+6\rho}{4\rho}(6\rho-d)>3(1-3\rho)>0.
\end{equation}
Expand \eqref{eq:root-polynomial-decomposition} at \(H^2=L\):
\begin{equation}\label{eq:lower-boundary-expansion}
 P(w)=\left.P(w)\right|_{H^2=L}
    +(H^2-L)\bigl[P_1(w)+2LP_2(w)\bigr] +(H^2-L)^2P_2(w).
\end{equation}
We have \(H^2>L\). Moreover, \eqref{eq:positive-d-f2-square} gives
\(P_2(w)\ge2(1-3\rho)>0\) whenever \(\eta>0\).
It remains to show
\[
 P_1(w)+2LP_2(w)>0,\qquad
 \left.P(w)\right|_{H^2=L}>0.
\]
For the first inequality, the expansion in powers of \(6\rho-d\) is
\begin{equation}\label{eq:lower-slope-expansion}
\begin{aligned}
 P_1(w)+2LP_2(w)={}&\left.
\bigl[P_1(w)+6(1-3\rho)P_2(w)\bigr]
\right|_{d=6\rho}\\
 &+(6\rho-d)\widetilde{P}_1(w)
 +(6\rho-d)^2\widetilde{P}_2(w),
\end{aligned}
\end{equation}
where
\begin{equation}\label{eq:lower-slope-quadratics}
\medmuskip=1.6mu \thickmuskip=3mu \thinmuskip=2mu
\begin{aligned}
\widetilde{P}_1(w)
={}&8\rho(1+3\rho)
\Bigl(
w+\frac{2-3\rho-15\rho^2}
{4\rho(1+3\rho)}
\Bigr)^2+\frac{
63\rho^4+48\rho^2(1-3\rho)
+\rho(45-2\rho)+2
}{2\rho(1+3\rho)}
>0,\\[6pt]
\widetilde{P}_2(w)
={}&2\rho
\Bigl(w+\frac{1-6\rho}{4\rho}\Bigr)^2
+\frac{5+20\rho-44\rho^2}{8\rho}
>0.
\end{aligned}
\end{equation}
Indeed, \(0<\rho<1/3\) implies
\[
45-2\rho>0,\qquad
20-44\rho>\frac{16}{3}>0.
\]
The endpoint estimates \eqref{eq:root-middle-f1-bound}
and \eqref{eq:positive-d-f2-square}, evaluated at \(d=6\rho\), give
\[
\left.
\bigl[P_1(w)+6(1-3\rho)P_2(w)\bigr]
\right|_{d=6\rho}
\ge 18\rho+12(1-3\rho)^2.
\]
Since \(6\rho-d>0\), it follows that
\begin{equation}\label{eq:lower-boundary-slope}
\begin{aligned}
P_1(w)+2LP_2(w)
>18\rho+12(1-3\rho)^2>0.
\end{aligned}
\end{equation}

For the second inequality, first note the consequences of \(d<6\rho\):
\begin{equation}\label{eq:lower-factor-bounds}
\begin{aligned}
 18\rho-(1+6\rho)d&\ge12\rho(1-3\rho)>0,\\
 2+6\rho-(1+2\rho)d&\ge2-12\rho^2>\frac23,\\
 4-6\rho-(1-2\rho)d&\ge4-12\rho+12\rho^2>4-12\rho>0.
\end{aligned}
\end{equation}
In particular, the coefficient of \(w^2\) in
\(\left.P(w)\right|_{H^2=L}\) satisfies
\[
 \frac12\eta^2[2+6\rho-(1+2\rho)d]>\frac{\eta^2}{3}>0.
\]
Set \(H^2=L\) in \eqref{eq:root-polynomial-decomposition}
and complete the square in \(w\). This gives
\begin{equation}\label{eq:lower-boundary-minimum}
\begin{aligned}
 &\min_{w\in\mathbb R}
 \left.P(w)\right|_{H^2=L}
 =\frac{[18\rho-(1+6\rho)d]\,[4-6\rho-(1-2\rho)d]}
        {16\rho^2[2+6\rho-(1+2\rho)d]}\\
 &\quad\times\Bigl[(1+2\rho)(1+4\rho)(6\rho-d)^2
      +(36\rho^3+66\rho^2+24\rho+1)(6\rho-d)\\
 &\qquad+12\rho(1+14\rho-18\rho^2-42\rho^3)\Bigr]>0.
\end{aligned}
\end{equation}
The factors before the bracket are positive by
\eqref{eq:lower-factor-bounds}. The terms inside are nonnegative,
and the last is positive because
\[
 1+14\rho-18\rho^2-42\rho^3
 =1+\frac{10}{3}\rho
  +\rho(1-3\rho)\left(\frac{32}{3}+14\rho\right)>0.
\]
Insert \eqref{eq:lower-boundary-slope} and
\eqref{eq:lower-boundary-minimum} into \eqref{eq:lower-boundary-expansion}.
Since \eqref{eq:lower-boundary-gap} holds and \(P_2(w)>0\), we obtain
\[
 P(w)>\left.P(w)\right|_{H^2=L}>0,
\]
contrary to \eqref{eq:root-common-equations}.

\smallskip\noindent\emph{The interval \(18\rho<d<4+6\rho\).}
For this interval we need \(Q_0\) and \(Q_1\) in
\eqref{eq:root-polynomial-decomposition}. Collecting powers of \(H^2\)
in \(Q\), as obtained from \eqref{eq:critical-compatibility-two}, gives
\begin{equation}\label{eq:root-Q-coefficients}
\begin{aligned}
 Q_0(w)={}&6\rho^2d(d-18\rho)w^2
 -\rho\bigl[(5+22\rho)d^2-(90\rho+144\rho^2)d
                                      +432\rho^2\bigr]w\\
 &+\frac14\bigl[(3+28\rho+44\rho^2)d^2
                  -2\rho(59+78\rho)d+72\rho^2\bigr],\\[3pt]
 Q_1(w)={}&4\rho^2(d-18\rho)w^2
 -2\rho\bigl[(1+14\rho)d-10\rho-60\rho^2\bigr]w\\
 &+\frac\rho2\bigl[(15+30\rho)d+156\rho^2-154\rho-20\bigr].
\end{aligned}
\end{equation}
At \(d=18\rho\), the quadratic term of \(Q\) vanishes.
The coefficient of \(w\) is \(-8\rho^2(H^2+27\rho)(H^2+21\rho+2)\),
so \(Q\) is linear at this endpoint. The endpoint has already been
excluded by \(P>0\).

By \eqref{eq:root-polynomial-decomposition},
\[
\begin{aligned}
 P(w)+\frac{H^2}{3\rho}Q(w)
 &=2\rho d(dw-2d+6)^2+H^2\left(P_1(w)+\frac{Q_0(w)}{3\rho}\right)\\
 &\quad+H^4\left(P_2(w)+\frac{Q_1(w)}{3\rho}\right)
      +\frac83\rho H^6(1-w).
\end{aligned}
\]
Since \(d>18\rho\) and \eqref{eq:root-w-below-one} gives \(w<1\),
the constant term is nonnegative and the coefficient of \(H^6\) is positive.
We need lower bounds for the coefficients of \(H^2\) and \(H^4\).

\begin{samepage}
Insert \eqref{eq:root-P-coefficients} and \eqref{eq:root-Q-coefficients}.
Group terms by powers of \(d-18\rho\) and complete squares in \(w\).
For \(w\le1\), we obtain
\begin{equation}\label{eq:root-positive-coefficients}
\begin{aligned}
 &P_1(w)+\frac{Q_0(w)}{3\rho}
 =\frac{(d-18\rho)^2}{36\rho}
 \Bigl[(3+2\rho-4\rho w)^2
       +16\rho^2(13-8w)(2-w)\Bigr]\\[3pt]
 &\qquad{}+\frac{d-18\rho}{24}\Bigl[7(4-21\rho+6\rho w)^2
      +9\rho^2\bigl(260(1-w)^2+724(1-w)+65\bigr)\Bigr]\\[3pt]
 &\qquad{}+24\rho\Bigl[\bigl(6\rho(1-w)-2(1-3\rho)\bigr)^2
       +81\rho^2(1-w)+(1-3\rho)^2\Bigr]>0,\\[6pt]
 &P_2(w)+\frac{Q_1(w)}{3\rho}
 =\frac{d-18\rho}{3}
       \bigl[4\rho(1-w)^2+2(10\rho+1)(1-w)+1\bigr]\\[3pt]
 &\qquad{}+\frac83\Bigl[\bigl(1-3\rho-2\rho(1-w)\bigr)^2
                   +2\rho^2(1-w)(28-w)\Bigr]>0.
\end{aligned}
\end{equation}
\end{samepage}
For \(d>18\rho\) and \(w\le1\), every summand in
\eqref{eq:root-positive-coefficients} is nonnegative.
Retain \((1-3\rho)^2\) in the first expansion and the constant \(1\)
in the first bracket of the second expansion. Then
\begin{equation}\label{eq:root-positive-coefficient-bounds}
 P_1(w)+\frac{Q_0(w)}{3\rho}
 \ge24\rho(1-3\rho)^2>0,\qquad P_2(w)+\frac{Q_1(w)}{3\rho}
 \ge\frac{d-18\rho}{3}>0.
\end{equation}

Combine the preceding expansion with \eqref{eq:root-common-equations}
and \eqref{eq:root-positive-coefficient-bounds} to obtain
\begin{equation}\label{eq:root-positive-combination}
 0=P(w)+\frac{H^2}{3\rho}Q(w)
 \ge 24\rho H^2(1-3\rho)^2+\frac{H^4}{3}(d-18\rho)>0.
\end{equation}
For \(d\le18\rho\), we have proved \(P(w)>0\) for every real \(w\).
For \(d>18\rho\), \eqref{eq:root-w-below-one} and
\eqref{eq:root-positive-combination} rule out a common root.
Both cases contradict \eqref{eq:root-common-equations}.
Therefore \(\nabla h=0\).
\end{proof}

\subsection{The case \texorpdfstring{\(\nabla h=0\)}{nabla h = 0}}

We now use the minimum condition \(\nabla^2S\ge0\).
The argument rests on a matrix identity whose left-hand side
has rank at most one.

\begin{lemma}\label{prop:v6-tzero}
Let \(x:M^3\to\mathbb S^4\) have constant
\(H=\operatorname{tr}A<0\) and \(K=\det A>0\).
At a local minimum \(p\) of \(S\) with three distinct principal
curvatures, \(h_{123}\ne0\) in every orthonormal basis of \(T_pM\)
that diagonalizes \(A\).
\end{lemma}

\begin{proof}
Suppose that \(h_{123}=0\) in some such basis at \(p\).
Since \(\nabla S(p)=0\), Lemma~\ref{lem:B-first-order}
gives \(\nabla h(p)=0\). The minimum condition also gives
\(\ZeroProofHessian(p)\ge0\). Put \(\rho=-K/H>0\).

\smallskip
\noindent\emph{Scalar and trace identities.}
Choose a local principal frame near \(p\) with
\(\lambda_1<\lambda_2<0<\lambda_3\). Then
\(h_{123}=(\nabla h)(e_1,e_2,e_3)\) is a smooth function.
The relation \(h_{123}h_{123i}=0\) at \(p\) gives no information
about \(h_{123i}\), since \(h_{123}(p)=0\). We therefore
differentiate \eqref{eq:full-t-square} twice. This determines
the products \(h_{123i}h_{123j}\) at \(p\).
First, substituting \(K=-\rho H\) into that identity gives,
throughout this neighborhood,
\begin{equation}\label{st0:t2}
\begin{aligned}
h_{123}^2
={}&\frac14\left[
(1+6\rho)S-(1+2\rho)H^2-18\rho
\right]\\
&+\frac1{4\ZeroProofGaps}
\left\langle
\left[\ZeroProofPositive I-\ZeroProofShift^2\right]
\nabla S,\nabla S
\right\rangle.
\end{aligned}
\end{equation}
Indeed, the identities
\[
\begin{aligned}
\sum_j\frac1{F'(\lambda_j)^2}
+\frac2{\lambda_i}
\sum_{j\ne i}\frac{\lambda_j}{F'(\lambda_j)^2}&=
\frac{2(S\lambda_i^2-6K\lambda_i+HK)}
{\lambda_i^2\ZeroProofGaps},
\\[4pt]
\rho(S+9\rho)
-\left(\frac K{\lambda_i}+3\rho\right)^2&=
\rho\frac{S\lambda_i^2-6K\lambda_i+HK}
{\lambda_i^2}
\end{aligned}
\]
give the gradient term in this form.

At \(p\), we have \(\nabla S=0\) and \(h_{123}=0\).
Hence \eqref{st0:t2} gives
\begin{equation}\label{st0:qrelation}
(1+6\rho)S-(1+2\rho)H^2-18\rho=0,\qquad H^2+18\rho-S
=\frac{4\rho(H^2+27\rho)}{1+6\rho}>0.
\end{equation}

Since \(\nabla h(p)=0\), we have
\[
 e_i(h_{123})(p)=h_{123i}(p).
\]
Equations \eqref{eq:full-Codazzi}, \eqref{eq:full-Ricci} and
\eqref{eq:B-mixed-eigenvalue-Hessian} give
\[
 h_{1231}=h_{1213}=h_{1123}
 =\frac{\lambda_1S_{23}}{2F'(\lambda_1)},
 \qquad\text{and cyclically}.
\]
The term involving \(k\) in \eqref{eq:B-Hessian-corrected-Cartan}
vanishes because \(h_{123}=0\). The remaining identity also holds
for \(j=i\), when both sides vanish. Multiply it by
\(2(K/\lambda_j+3\rho)\) and sum over \(j\). By
\eqref{eq:B-reconstruction-Lagrange},
\[
 \sum_j\frac{\lambda_j}{F'(\lambda_j)}
       \left(\frac K{\lambda_j}+3\rho\right)
 =K\sum_j\frac1{F'(\lambda_j)}
   +3\rho\sum_j\frac{\lambda_j}{F'(\lambda_j)}=0.
\]
Using \(K=-\rho H\) and \eqref{st0:qrelation}, we obtain
\[
\begin{aligned}
 \frac{\lambda_i}{F'(\lambda_i)}
    \sum_j\left(\frac K{\lambda_j}+3\rho\right)S_{jj}
 &=2\sum_j\left(\frac K{\lambda_j}+3\rho\right)
       (\lambda_i-\lambda_j)(1+\lambda_i\lambda_j)\\
 &=\lambda_i\bigl[(1+2\rho)H^2-(1+6\rho)S+18\rho\bigr]=0.
\end{aligned}
\]
Since \(\lambda_i/F'(\lambda_i)\ne0\), we obtain the trace identity
\begin{equation}\label{st0:trace}
\operatorname{tr}
\left(\ZeroProofShift\ZeroProofHessian\right)=0.
\end{equation}

\smallskip
\noindent\emph{The matrix identity.}
The equalities \(h_{123}=0\) and \(S_k=0\) at \(p\), for all \(k\), give
\[
 \bigl(\nabla^2(h_{123}^2)\bigr)_{ij}=2h_{123i}h_{123j},\qquad
 \bigl(\nabla^2(S_kS_l)\bigr)_{ij}=S_{ki}S_{lj}+S_{kj}S_{li}.
\]
We differentiate \eqref{st0:t2} twice and evaluate at \(p\):
\[
\medmuskip=3mu \thickmuskip=4mu
2h_{123i}h_{123j}
=\frac{1+6\rho}{4}S_{ij}
+\frac1{2\ZeroProofGaps}
\sum_{k,l}S_{ik}
\left[\ZeroProofPositive I-\ZeroProofShift^2\right]_{kl}
S_{lj}.
\]
In this frame,
\[
 K[A^{-1},\nabla^2S]_{32}
 =K\left(\frac1{\lambda_3}-\frac1{\lambda_2}\right)S_{23}
 =\lambda_1(\lambda_2-\lambda_3)S_{23}
 =2\prod_{i<j}(\lambda_i-\lambda_j)h_{1231},
\]
and the other two entries follow by cyclic permutation. Multiplying
the identity for \(2h_{123i}h_{123j}\) by \(2\ZeroProofGaps\), we obtain
\begin{equation}\label{st0:invariantmatrix}
\medmuskip=2mu \thickmuskip=3mu \thinmuskip=2mu
\begin{aligned}
&\ZeroProofColumn\ZeroProofColumn^{\mathsf T}
 =4\ZeroProofGaps\bigl(h_{123i}h_{123j}\bigr)_{i,j}\\
&\quad=\ZeroProofFactor\ZeroProofHessian+\ZeroProofHessian
\left[\ZeroProofPositive I-\ZeroProofShift^2\right]
\ZeroProofHessian.
\end{aligned}
\end{equation}

Under an orthogonal change of basis, the commutator column
transforms as a vector up to a sign. Its outer product is therefore
independent of the choice of orientation. Hence the first and last
expressions in \eqref{st0:invariantmatrix} agree in every orthonormal
basis. The middle expression is computed in a basis that
diagonalizes \(A\).

Expanding the principal minors of \(\ZeroProofShift\) and using
\eqref{st0:qrelation}, we also have
\begin{equation}\label{st0:positive}
\begin{aligned}
 0&<2\rho(H^2+18\rho-S)=\rho(S+9\rho)+HK+3\rho(H^2-S)+27\rho^2\\
  &=\ZeroProofPositive+\sum_{i<j}
 \left(\ZeroProofShift_{ii}\ZeroProofShift_{jj}-\ZeroProofShift_{ij}^2\right).
\end{aligned}
\end{equation}

\smallskip
\noindent\emph{Exclusion of full rank.}
We claim that
\[
\ZeroProofPositive I-\ZeroProofShift^2
\]
has at least two positive eigenvalues.

The eigenvalues of \(\ZeroProofShift\) are
\(K/\lambda_i+3\rho\). The middle eigenvalue satisfies
\[
0<\frac H{\lambda_1}<2,
\qquad
\rho<\frac K{\lambda_1}+3\rho
<3\rho<\sqrt{\ZeroProofPositive}.
\]
If the matrix had at most one positive eigenvalue, then
\[
\frac K{\lambda_2}+3\rho
\le-\sqrt{\ZeroProofPositive},
\qquad
\frac K{\lambda_3}+3\rho
\ge\sqrt{\ZeroProofPositive}.
\]
It would then follow that
\[
\begin{aligned}
&\left(\frac K{\lambda_1}
+\frac K{\lambda_2}+6\rho\right)
\left(\frac K{\lambda_1}
+\frac K{\lambda_3}+6\rho\right)\le
\left(\frac K{\lambda_1}+3\rho\right)^2
-\ZeroProofPositive.
\end{aligned}
\]
Together with \eqref{st0:positive}, this would give
\begin{equation}
\label{eq:zero-positive-inertia-contradiction}
\begin{aligned}
0
&<2\rho(H^2+18\rho-S)=\ZeroProofPositive
+\sum_{i<j}
\left(\frac K{\lambda_i}+3\rho\right)
\left(\frac K{\lambda_j}+3\rho\right)
\le0,
\end{aligned}
\end{equation}
a contradiction.

Suppose that \(\ZeroProofHessian>0\). Multiply the first and last
expressions in \eqref{st0:invariantmatrix} on both sides by
\((\ZeroProofHessian)^{-1}\). The left-hand side has rank at most
one. The right-hand side has at least two positive eigenvalues:
adding \(\ZeroProofFactor(\ZeroProofHessian)^{-1}\), which is
positive definite, cannot decrease their number. Hence
\begin{equation}
\label{eq:zero-positive-rank-contradiction}
2\le
\operatorname{rank}\left[
\ZeroProofFactor(\ZeroProofHessian)^{-1}
+\ZeroProofPositive I-\ZeroProofShift^2
\right]\le1,
\end{equation}
which is impossible. Hence
\[
\operatorname{rank}\ZeroProofHessian\le2.
\]

\smallskip
\noindent\emph{Exclusion of lower ranks.}
If \(\operatorname{rank}\ZeroProofHessian=0\), substitute
\((i,j,k)=(1,2,3)\) and \(h_{123}=0\) into
\eqref{eq:B-Hessian-corrected-Cartan}. Multiplying by \(2\), we obtain
\begin{equation}
\label{eq:zero-rank-zero-contradiction}
0=2(\lambda_1-\lambda_2)
(1+\lambda_1\lambda_2)<0.
\end{equation}

This excludes rank zero. For ranks one and two, choose an
orthonormal basis at \(p\) that diagonalizes \(\ZeroProofHessian\).
Then
\[
\ZeroProofHessian=\operatorname{diag}(a,b,0),
\qquad a>0,\quad b\ge0.
\]
The operator \(A\) need not be diagonal in this basis. The
\((3,3)\) entries of the first and last expressions in
\eqref{st0:invariantmatrix} give
\[
 (a-b)^2\ZeroProofShift_{12}^2=0.
\]
Together with \eqref{st0:trace}, this yields
\begin{equation}\label{eq:zero-off-diagonal-vanishing}
(a-b)\ZeroProofShift_{12}=0,
\qquad
a\ZeroProofShift_{11}
+b\ZeroProofShift_{22}=0.
\end{equation}

The column in \eqref{st0:invariantmatrix} begins with
\(b\ZeroProofShift_{23}\) and \(-a\ZeroProofShift_{13}\).
Comparison of the \((1,1)\) and \((2,2)\) entries gives
\begin{equation}\label{eq:zero-hessian-diagonal}
\medmuskip=2mu \thickmuskip=3mu \thinmuskip=2mu
\begin{aligned}
&a^2\ZeroProofShift_{13}^2
+b^2\ZeroProofShift_{23}^2\\
&\;=
a^2\left(
\ZeroProofPositive
-\ZeroProofShift_{11}^2
-\ZeroProofShift_{12}^2
\right)
+\ZeroProofFactor a\\
&\;=
b^2\left(
\ZeroProofPositive
-\ZeroProofShift_{22}^2
-\ZeroProofShift_{12}^2
\right)
+\ZeroProofFactor b.
\end{aligned}
\end{equation}
Since
\[
a^2\ZeroProofShift_{11}^2
=b^2\ZeroProofShift_{22}^2,\qquad (a^2-b^2)\ZeroProofShift_{12}^2=0,
\]
the difference of the two expressions in
\eqref{eq:zero-hessian-diagonal} is
\[
(a-b)
\left[
\ZeroProofPositive(a+b)+\ZeroProofFactor
\right]=0.
\]
The second factor is positive. Thus
\[
a=b>0,
\qquad
\ZeroProofShift_{22}
=-\ZeroProofShift_{11}.
\]

The sum of the principal two-by-two minors of
\(\ZeroProofShift\) therefore reduces to
\[
-\ZeroProofShift_{11}^2
-\ZeroProofShift_{12}^2
-\ZeroProofShift_{13}^2
-\ZeroProofShift_{23}^2.
\]
Substitute \(a=b\) into \eqref{eq:zero-hessian-diagonal} to obtain
\[
\begin{aligned}
&\ZeroProofPositive
-\ZeroProofShift_{11}^2
-\ZeroProofShift_{12}^2
-\ZeroProofShift_{13}^2
-\ZeroProofShift_{23}^2\\
&\qquad=-\frac{1}{a}\ZeroProofFactor.
\end{aligned}
\]
Together with \eqref{st0:positive}, this gives
\begin{equation}\label{st0:rank-two-negative}
 0<2\rho(H^2+18\rho-S)
 =-\frac{1+6\rho}{2a}\ZeroProofGaps<0,
\end{equation}
a contradiction. This completes the proof.
\end{proof}

\endgroup

\subsection{Completion of the proof}

The two preceding lemmas prove the minimum obstruction.

\begin{proof}[Proof of Proposition~\ref{prop:minimum-obstruction}]
Suppose that \(S\) has a local minimum \(p\) with distinct principal
curvatures. By Lemma~\ref{prop:simple-nondegenerate-minimum},
\(\nabla h(p)=0\). In particular, \(h_{123}=0\), contrary to
Lemma~\ref{prop:v6-tzero}.
\end{proof}

\begin{proof}[Proof of Theorem~\ref{thm:B}]
It suffices to consider \(H/K\le-3\).
Choose the unit normal so that \(H<0<K\). Suppose first that
\(H/K<-3\). Then \(0<\rho=-K/H<1/3\), and
Proposition~\ref{prop:double-root-exclusion} excludes repeated
principal curvatures. Compactness gives a minimum of \(S\),
contradicting Proposition~\ref{prop:minimum-obstruction}.

It remains to consider \(H/K=-3\). The theorem of de Almeida and
Brito~\cite[Theorem~1.4]{AlmeidaBrito1997} gives isoparametricity.
The signs of \(H\) and \(K\) exclude a geodesic sphere. For a
standard product of a circle and a two-sphere, we may take
\(\lambda_1=\lambda_2\) and \(\lambda_1\lambda_3=-1\). Then
\[
 \frac{H}{K}=\frac{2\lambda_1+\lambda_3}{\lambda_1^2\lambda_3}
 =-2+\frac{1}{\lambda_1^2}>-2.
\]
This excludes the product case. There are therefore three distinct
principal curvatures. Cartan's classification~\cite{Cartan1939}
shows that \(x\) maps each component into a regular tube around
the Veronese surface. The map is a local diffeomorphism and hence
a finite covering by compactness. Conversely, every non-minimal
member of Cartan's family satisfies \(H+3K=0\), so equality holds.
\end{proof}

\section{The classification theorems}\label{sec:classification}

\subsection{The immersed case}\label{sec:immersed}

We first treat constant \(H\) and \(K\equiv0\). This case is local.

\begin{lemma}\label{lem:zero-determinant}
Let \(x:M^3\to\mathbb S^4\) be an oriented immersed hypersurface.
If \(H\) is constant and \(K\equiv0\), then \(H=0\).
\end{lemma}

\begin{proof}
Suppose that \(\rank A=2\) at some point. Since \(K\equiv0\),
\(d\nu=-dx\circ A\) has rank two nearby. Thus the local
image of \(\nu\) is a surface. The identities
\(\langle x,\nu\rangle=0\) and \(\langle x,d\nu\rangle=0\)
place \((\nu,x)\) in its unit normal bundle. Both manifolds have
dimension three. Since \(x\) is an immersion, \((\nu,x)\) is a
local diffeomorphism.

At \((p,\mu)=(\nu,x)\), denote the shape operator of the surface
in the direction \(\mu\) by \(A_\mu\). If \(Ae_i=\lambda_i e_i\)
and \(\lambda_i\ne0\), then \(dx(e_i)=-d\nu(e_i)/\lambda_i\)
is tangent to the surface. The tangential part of the Weingarten
formula is
\[
 dx(e_i)=-A_\mu d\nu(e_i)=\lambda_i A_\mu dx(e_i).
\]
Thus \(A_\mu\) is invertible and \(H=\operatorname{tr}(A_\mu^{-1})
=\operatorname{tr}A_\mu/\det A_\mu\).
For fixed \(p\), this identity holds on an open arc of the unit
normal circle. The function \(H\) is constant and \(A_\mu\) is
linear in \(\mu\). Hence the trigonometric polynomial
\(\operatorname{tr}A_\mu-H\det A_\mu\) vanishes on the whole
circle. Since \(A_{-\mu}=-A_\mu\),
\[
 H\det A_\mu=\operatorname{tr}A_\mu
 =-\operatorname{tr}A_{-\mu}=-H\det A_\mu.
\]
On the original arc, \(\det A_\mu\ne0\). Therefore \(H=0\).

If \(\rank A\leq1\) everywhere, the principal curvatures are
\(H,0,0\). We substitute \(S=H^2\) and
\(\operatorname{tr}(A^3)=H^3\) into \eqref{eq:contracted-Simons}
to obtain
\[
 0=\tfrac12\Delta S=|\nabla h|^2+2H^2.
\]
This also gives \(H=0\).
\end{proof}

\begin{proof}[Proof of Theorem~\ref{thm:classification}]
We work on a connected component of the compact unit-normal cover.
Suppose that any two of \(H,K,R\) are constant.

When \(H,R\) are constant, Chang's theorem~\cite{Chang1993}
gives isoparametricity.

Now suppose that \(H,K\) are constant. If \(K=0\),
Lemma~\ref{lem:zero-determinant} gives \(H=0\). When \(R\) is
constant, the preceding case applies; otherwise we obtain
\textup{(ii)}. If \(K\ne0\), Theorem~\ref{thm:B} gives
\(H/K\ge-3\). The theorem of de Almeida and
Brito~\cite[Theorem~1.4]{AlmeidaBrito1997} then gives \textup{(i)}.

It remains to consider constant \(R,K\). The case \(R\ge0\)
is due to de Almeida and Brito~\cite[Theorem~1.3]{AlmeidaBrito1997}.
Suppose that \(R<0\). If \(K=0\), take \(\lambda_3=0\).
Equation \eqref{eq:R-HS} gives
\(\lambda_1\lambda_2=(R-6)/2<-3\), so \(\rank A=2\)
everywhere. The hypersurface is complete because it is closed.
The theorem of Bryant, Florit and Ziller~\cite[Theorem~1]{BFZ2025}
then identifies its image with Cartan's minimal hypersurface in
\(\mathbb S^4\), up to congruence. But the Cartan hypersurface
has \(R=0\), contrary to the assumption.

Finally, suppose that \(K\ne0\). Since \(A\) is invertible,
the polar map \(x^*=\nu\) is an immersion of the compact
unit-normal cover. Its unit normal is \(x\), and its principal
curvatures satisfy
\begin{equation}\label{eq:polar-HK-C}
 \lambda_i^*=\lambda_i^{-1},\qquad K^*=\frac1K,\qquad H^*=\frac{H^2-S}{2K}=\frac{R-6}{2K},\qquad
 \frac{H^*}{K^*}=\frac{R-6}{2}<-3.
\end{equation}
The quantities \(H^*,K^*\) are constant and \(K^*\ne0\).
Theorem~\ref{thm:B} gives \(H^*/K^*\ge-3\), contradicting
\eqref{eq:polar-HK-C}. The two alternatives in the theorem are
mutually exclusive, since an isoparametric hypersurface has
constant scalar curvature.
\end{proof}

For case \textup{(ii)} of Theorem~\ref{thm:classification},
Ramanathan's theorem~\cite[Theorem~2.5]{Ramanathan1990} gives
the following description. After passing to the orientable double
cover if necessary, there are a compact surface \(N^2\) and
a branched minimal immersion \(\varphi:N^2\to\mathbb S^4\) such that
\[
 x=\Psi_\varphi\circ\tau,\qquad
 \tau:M^3\to N_\varphi,\qquad \Psi_\varphi(p,\mu)=\mu.
\]
Here \(N_\varphi\) is the unit normal bundle of \(\varphi\).
The normal planes of the surface extend across the branch
points~\cite{Ramanathan1990}. Since \(x\) is an immersion,
\(\tau\) is a local diffeomorphism. Compactness makes it a
finite covering of the component it meets.

\subsection{The embedded case}\label{sec:embedded}

By Theorem~\ref{thm:classification}, only closed minimal
hypersurfaces with vanishing Gauss--Kronecker curvature remain.
We use their great circles of relative nullity. The antipodal map
preserves each circle and interchanges the two sides of the
hypersurface.

\begin{proof}[Proof of Theorem~\ref{thm:embedded}]
Let \(M\) be connected and embedded, with \(H=K=0\).
We may assume that it is not totally geodesic and identify it
with its image. The separation theorem gives a global unit
normal \(\nu\) in \(\Sph^4\).

\smallskip
\noindent\emph{The circle bundle.}
On the open dense set where \(A\ne0\), the kernel of \(A\) is a
line bundle. It extends smoothly over the totally geodesic points
to a line bundle \(\mathcal D\) on \(M\). To see this, use
Ramanathan's factorization of the Gauss map
\(\nu=\varphi\circ Q\)~\cite[Theorem~2.5 and the discussion following Lemma~2.8]{Ramanathan1990}.
The map \(Q\) is a submersion onto the space of leaves, and
\(\mathcal D=\ker dQ\). See also Savas-Halilaj~\cite[Sections~5 and~6]{SH}.
If \(\mathcal D\) is orientable, let \(\pi:\widehat M\to M\)
be the identity. Otherwise take its orientation covering.
Put \(q=\deg\pi\) and \(\widehat x=x\circ\pi\).

Choose a unit section \(T\) of the lifted line bundle. Its integral
curves are geodesics, and \(AT=0\). Set \(\mathcal H=T^\perp\).
Let \(J_0\) be rotation through \(\pi/2\) on the oriented plane
bundle \(\mathcal H\). The Codazzi equation gives
\[
 -\nabla_XT=vX+uJ_0X,\qquad X\in\mathcal H .
\]
The functions \(u,v\) are harmonic and satisfy
\(Tv=v^2-u^2+1,\ Tu=2uv\)
\cite[Section~5 and the proof of Theorem~1.2]{SH}.
Compactness makes them constant. The two equations then give
\(v=0\) and \(u^2=1\). Thus \(T\) is Killing, and
\(JX=-\nabla_XT\) is a complex structure on \(\mathcal H\).

Each orbit of \(T\) maps onto a unit great circle. Since \(x\)
is an embedding, both the point of \(M\) and its unit tangent
return after time \(2\pi\). The least period on \(\widehat M\)
is therefore \(2\pi\), including when \(q=2\). The quotient
\(\Sigma=\widehat M/S^1\) is a closed surface. The horizontal
metric and \(J\) descend to \(\Sigma\), making it a Riemann surface.

When \(q=2\), the deck transformation sends \(T\) to \(-T\)
and induces an antiholomorphic involution \(\sigma\) of \(\Sigma\).
This involution has no fixed points. Otherwise the deck
transformation would reverse orientation on an invariant circle
and have a fixed point there. Hence \(M\) is a circle bundle
over a surface \(B\), where \(B=\Sigma\) if \(q=1\) and
\(B=\Sigma/\langle\sigma\rangle\) if \(q=2\).

To compute the Euler number of the lifted bundle, define
\[
 \xi=\frac{\widehat x+i\,d\widehat x(T)}{\sqrt2},\qquad
 \Phi:\Sigma\longrightarrow\mathbb{CP}^4,\quad
 \Phi([p])=[\xi(p)].
\]
Along an orbit, \(\xi\) changes by the factor \(e^{-it}\).
For \(X\in\mathcal H\),
\begin{equation}\label{eq:emb-lift}
 d\xi(X)=\frac{d\widehat x(X)-i\,d\widehat x(JX)}{\sqrt2},
 \qquad d\xi(JX)=i\,d\xi(X).
\end{equation}
The vector \(d\xi(X)\) is Hermitian orthogonal to \(\xi\)
and has length \(|X|\). Hence \(\Phi\) is a holomorphic
isometric immersion for the Fubini--Study metric of holomorphic
sectional curvature \(4\). Up to reversal of the fiber orientation,
\(\xi\) identifies \(\widehat M\) with the unit circle bundle
of \(\Phi^*\mathcal O(-1)\). Its absolute Euler number is
\[
 d=\deg\Phi^*\mathcal O(1)=\frac{\operatorname{Area}(\Sigma)}{\pi}>0 .
\]

\smallskip
\noindent\emph{The base surface.}
Let \(X_+\) and \(X_-\) be the closures of the two components
of \(\Sph^4\setminus M\). The normal is constant in \(\R^5\)
along each great circle, since \(d\nu\) vanishes on \(\mathcal D\).
Thus the antipodal map \(\iota\) satisfies
\[
 \nu(-p)=\nu(p),\qquad d\iota_p\big(\nu(p)\big)=-\nu(-p).
\]
Therefore \(\iota\) interchanges \(X_+\) and \(X_-\).
By Mayer--Vietoris, the two inclusions induce an isomorphism
\[
 H_1(M;\mathbb Q)\longrightarrow
 H_1(X_+;\mathbb Q)\oplus H_1(X_-;\mathbb Q).
\]
The projection \(M\to B\) also induces an isomorphism on
\(H_1\) over \(\mathbb Q\). Indeed, apply the Gysin sequence
to \(\widehat M\to\Sigma\) and take invariants under the
deck group, using \(d\ne0\). Since \(\iota\) covers the
identity of \(B\), it acts trivially on \(H_1(M;\mathbb Q)\).
It also interchanges the two summands above. Both summands
therefore vanish, and \(H_1(B;\mathbb Q)=0\). Thus \(B\)
is a two-sphere or a real projective plane. In either case,
\(\Sigma\) is a two-sphere.

\smallskip
\noindent\emph{The degree.}
To show that \(d>1\), we compute the Gaussian curvature \(K_\Sigma\).
Let \(X\) be the horizontal lift of a local unit vector field on
\(\Sigma\). Since \(JX=-\nabla_XT\),
\[
 \langle[X,JX],T\rangle
 =-\langle JX,\nabla_XT\rangle+\langle X,\nabla_{JX}T\rangle=2.
\]
Since \(AT=0\) and \(H=0\), we have \(\det(A|_{\mathcal H})=-S/2\).
Writing \(S\) also for its pullback to \(\widehat M\), we obtain
from the Gauss equation and O'Neill's formula~\cite{ONeill}
\begin{equation}\label{eq:emb-base-curvature}
 K_\Sigma([p])=1-\frac{S(p)}2+\frac34\langle[X,JX],T\rangle_p^2
             =4-\frac{S(p)}2,\qquad p\in\widehat M.
\end{equation}
Thus \(K_\Sigma\le4\), with strict inequality on a nonempty open set
since \(M\) is not totally geodesic. By Gauss--Bonnet on the
two-sphere \(\Sigma\),
\[
 4\pi=\int_\Sigma K_\Sigma\,dA<4\operatorname{Area}(\Sigma)=4\pi d.
\]

The homotopy sequence of the lifted circle bundle gives
\[
 \pi_1(\widehat M)\cong\mathbb Z/d\mathbb Z,\qquad
 |\pi_1(M)|=qd .
\]
Thus \(\pi_1(M)\) has a cyclic subgroup of order \(d>1\) and
index \(q\le2\), so it is nontrivial and solvable. Since \(M\)
embeds in \(\Sph^4\), the theorem of Crisp and Hillman~\cite{CH},
as stated in \cite[Theorem~5.2(1)]{Hillman}, gives
\(\pi_1(M)\cong Q_8\), the only nontrivial solvable group among
\(1,Q_8,\mathrm{SL}(2,5)\). As \(Q_8\) is not cyclic,
\[
                         q=2,\qquad d=4 .
\]

\smallskip
\noindent\emph{The induced metric.}
Identify \(\Sigma\) with \(\mathbb{CP}^1\) so that
\(\sigma(z)=-1/\bar z\). Choose a polynomial lift \(P\) of
degree four without common zeros. The relation
\(\Phi\circ\sigma=\overline\Phi\) allows us to arrange
\(z^4\overline{P(-1/\bar z)}=P(z)\): the two lifts differ by
a constant of modulus one, which is removed by a change of phase.

Let \((\, ,\, )\) denote the complex bilinear extension of the
Euclidean inner product. By \eqref{eq:emb-lift}, \(\xi\) and \(d\xi(X)\)
span a totally isotropic plane. Along a local section, \(P\) is
proportional to \(\xi\), so \(P\) and \(P'\) lie in this plane.
Differentiating \mbox{\((P,P)=(P',P')=0\)} gives
\[
 (P,P^{(j)})=0\qquad(0\le j\le3).
\]
Thus the polynomial \((P(z),P(w))\) of bidegree at most \((4,4)\)
is divisible by \((z-w)^4\). Using the reality condition on \(P\),
we obtain
\[
 \begin{aligned}
 (P(z),P(w))&=c(z-w)^4,\\
 |P(z)|^2&=\bar z^4(P(z),P(-1/\bar z))=c(1+|z|^2)^4
 \qquad(z\ne0).
 \end{aligned}
\]
Hence \(c>0\), and the norm formula extends to \(z=0\).
The induced metric on \(\Sigma\) is \(4|dz|^2/(1+|z|^2)^2\),
so \(K_\Sigma=1\). By \eqref{eq:emb-base-curvature}, \(S=6\).
Since \(H=K=0\), the principal curvatures are \(0,\sqrt3,-\sqrt3\),
as required.
\end{proof}

\section*{Use of AI-assisted tools}
AI-assisted tools were used to explore the extremum argument, organize
the case \(h_{123}=0\), develop the proof for embedded hypersurfaces,
check selected identities and edit the manuscript. The authors take
full responsibility for the mathematical content.

\end{document}